\documentclass[12pt,a4paper]{article}
\usepackage[T1]{fontenc}
\usepackage{lmodern}
\usepackage[margin=25mm,headheight=27pt]{geometry}
\usepackage{amsmath,amssymb,amsthm,mathtools}
\usepackage{booktabs,longtable,array,enumitem,microtype}
\usepackage[dvipsnames]{xcolor}
\usepackage{sectsty,needspace}
\allsectionsfont{\raggedright}
\usepackage{hyperref,fancyhdr}
\hypersetup{colorlinks=true,linkcolor=blue,citecolor=blue,urlcolor=blue,
 pdftitle={g-Rationality, g-regularity and C2-cofiniteness of unitary vertex operator algebras of CFT type},pdfauthor={Jiancai Sun and Ruochen Yang}}
\renewcommand{\refname}{References}
\newtheorem{theorem}{Theorem}[section]
\newtheorem{proposition}[theorem]{Proposition}
\newtheorem{lemma}[theorem]{Lemma}
\newtheorem{corollary}[theorem]{Corollary}
\theoremstyle{definition}\newtheorem{definition}[theorem]{Definition}
\newtheorem*{definition*}{Definition}

\theoremstyle{remark}\newtheorem{remark}[theorem]{Remark}
\newtheorem*{remark*}{Remark}

\newcommand{\VOAComplex}{\mathbb C}\newcommand{\R}{\mathbb R}\newcommand{\Q}{\mathbb Q}\newcommand{\Z}{\mathbb Z}
\newcommand{\N}{\mathbb Z_{\geq0}}\newcommand{\one}{\mathbf1}
\newcommand{\Span}{\operatorname{span}}\newcommand{\wt}{\operatorname{wt}}
\newcommand{\Aut}{\operatorname{Aut}}\newcommand{\End}{\operatorname{End}}
\newcommand{\Hom}{\operatorname{Hom}}
\newcommand{\id}{\operatorname{id}}
\newcommand{\Vir}{\operatorname{Vir}}\newcommand{\WMod}{\mathsf{WMod}}
\newcommand{\eps}{\varepsilon}
\newcommand{\HH}{\mathsf H}
\numberwithin{equation}{section}
\setlist{itemsep=3pt,topsep=5pt}
\begin{document}
\begin{center}
{\Large\bfseries $g$-Rationality, $g$-regularity and $C_2$-cofiniteness\\[3pt]
of unitary vertex operator algebras of CFT type\par}
\end{center}
\vspace{6pt}
\begingroup
\renewcommand{\thefootnote}{}
\endgroup
\begin{center}
Jiancai Sun\\
Department of Mathematics and Newtouch Center for Mathematics\\
Shanghai University, Shanghai 200444, China\\
E-mail address: \href{mailto:jcsun@shu.edu.cn}{jcsun@shu.edu.cn}
\end{center}
\vspace{0pt}
\begin{center}
Ruochen Yang\\
Department of Mathematics\\
Shanghai University, Shanghai 200444, China\\
E-mail address: \href{mailto:yangruochen@shu.edu.cn}{yangruochen@shu.edu.cn}
\end{center}
\thispagestyle{plain}
\begin{abstract}
We prove that, for a unitary vertex operator algebra $V$ of CFT type and an arbitrary finite-order automorphism $g$, $g$-regularity is equivalent to the conjunction of $g$-rationality and $C_2$-cofiniteness, without requiring $g$ to preserve a prescribed unitary structure. As an application, we consider the triple tensor product of the Ising vertex operator algebra and a cyclic permutation of order three. A construction based on the universal Virasoro vertex operator algebra of central charge zero gives a nonsimple vertex operator algebra of CFT type that is $g$-regular for an automorphism $g$ of order two but is not $C_2$-cofinite. Thus CFT type alone does not suffice for the criterion.
\end{abstract}
\par
{\linespread{0.92}\small\tableofcontents}

\section{Introduction}
\Needspace{3\baselineskip}
\subsection{Background}
Complete reducibility of modules is a fundamental problem in the representation theory of vertex operator algebras \cite{Zhu,DLMreg,DLMtw,Li,ABD}.
Rationality means that every admissible module is completely reducible \cite[Definition 2.5]{ABD}, whereas regularity requires every weak module to decompose as a direct sum of irreducible ordinary modules.
Regularity was introduced in \cite{DLMreg} and established there for standard examples, including affine vertex operator algebras at positive integral levels, Virasoro minimal series vertex operator algebras, and vertex operator algebras associated with positive-definite even lattices.
This notion extends the study of complete reducibility from modules equipped with compatible gradings to arbitrary weak modules.

Another condition closely related to complete reducibility is $C_2$-cofiniteness, namely, finite dimensionality of the quotient $V/C_2(V)$.
This condition originated in the study of modular invariance of characters of vertex operator algebras in \cite{Zhu} and expresses a finiteness property in terms of the mode products of $V$ itself.
By \cite[Theorem 3.8]{Li}, regularity implies $C_2$-cofiniteness. Conversely, \cite[Theorem 4.5]{ABD} shows that, for vertex operator algebras of CFT type, $C_2$-cofiniteness together with rationality implies regularity.
Thus, for a vertex operator algebra of CFT type,
\[
 \text{regularity}
 \quad\Longleftrightarrow\quad
 \text{rationality and }C_2\text{-cofiniteness}.
\]
This relates complete reducibility of all weak modules to complete reducibility of admissible modules and a finiteness condition on the vertex operator algebra itself.

Twisted modules arise naturally in orbifold theory and are an important tool in the study of fixed-point subalgebras under finite automorphism groups and their representations \cite{DLMtw,DLMmod}.
For a finite-order automorphism $g$, weak, admissible, and ordinary modules have corresponding $g$-twisted versions, leading to the notions of $g$-rationality and $g$-regularity \cite{DLMtw,Yamauchi}.
The relation between these conditions and $C_2$-cofiniteness is therefore a natural extension of the above regularity criterion to twisted representation theory.

\Needspace{3\baselineskip}
\subsection{The problem and the main theorem}
Let $V$ be a vertex operator algebra of CFT type, and let $g\in\Aut(V)$ have finite order.
As in the untwisted case, $g$-regularity requires every weak $g$-twisted module to decompose into irreducible ordinary modules, whereas $g$-rationality requires only complete reducibility of admissible $g$-twisted modules.
By \cite[Theorem 3.7]{Yamauchi}, we have
\begin{equation}\label{eq:known}
 C_2\text{-cofinite}+g\text{-rational}\ \Longrightarrow\ g\text{-regular}.
\end{equation}
Since $g$-regularity implies $g$-rationality, the key to the corresponding equivalence is the implication
\begin{equation}\label{eq:target}
 g\text{-regular}\ \Longrightarrow\ C_2\text{-cofinite}.
\end{equation}
We prove that a unitary structure suffices to establish this implication for every finite-order automorphism.

\begin{theorem}\label{thm:main-intro}
Let $V$ be a unitary vertex operator algebra of CFT type, and let $g\in\Aut(V)$ have finite order.
Then
\[
 V\text{ is }g\text{-regular}
 \quad\Longleftrightarrow\quad
 V\text{ is }g\text{-rational and }C_2\text{-cofinite}.
\]
Here $\Aut(V)$ denotes the group of all complex-linear vertex operator algebra automorphisms preserving the vacuum and the conformal vector; $g$ is not required to preserve the initially given unitary structure.
\end{theorem}

The unitary hypothesis in the main theorem means that $V$ itself admits a compatible positive-definite invariant Hermitian form.
A key step in the proof is to construct a new unitary structure invariant under the finite group $\langle g\rangle$, so that the subsequent antilinear transport applies to a general finite-order automorphism.
Section \ref{sec:example} illustrates the main theorem using the triple tensor product of the Ising vertex operator algebra and a cyclic permutation of order three.
Section \ref{sec:counter} constructs a nonsimple vertex operator algebra of CFT type for which \eqref{eq:target} fails. For simple vertex operator algebras of CFT type, the validity of this criterion for arbitrary finite-order automorphisms has yet to be settled.

\Needspace{3\baselineskip}
\subsection{Related work and contributions}\label{subsec:related-work}
In the twisted setting, the equivalence between $g$-regularity and the conjunction of $g$-rationality and $C_2$-cofiniteness was established in \cite[Theorem 4.5 and Corollary 4.6]{YS} for a class of finite-order inner automorphisms $g=\sigma_h=e^{-2\pi i h_0}$.
Here $h$ is a rational semisimple primary vector, and every eigenspace of $L(0)-h_0$ on $V$ is required to be finite-dimensional.
The proof in \cite{YS} uses the $\Delta$-operator and a weak module construction in the full dual to deduce finite dimensionality of $V/C_2(V)$ from twisted regularity.
We study the same problem for unitary vertex operator algebras of CFT type, allowing arbitrary finite-order automorphisms.

Our duality argument uses the full dual as in \cite{Li}, together with the results on standard twisted intertwining operators in \cite{LS} and the twisted Nahm inequality in \cite[Theorem 4.1]{HN}.
The latter controls the cofiniteness of the target module of a full intertwining operator in terms of the cofiniteness of its two input modules, allowing us first to establish a two-sided regularity criterion in the self-contragredient case.
We then use a unitary structure to relate the two regularity conditions in this criterion.
The required facts about unitary vertex operator algebras are established in \cite{DLunit,CKLW}, while the construction of a structure invariant under a finite group uses the matrix geometric mean introduced in \cite{ALM}.

\Needspace{3\baselineskip}
\subsection{Outline of the proof and organization of the paper}
The main task in Theorem \ref{thm:main-intro} is to prove \eqref{eq:target}.
The proof consists of two related parts.
First, in the self-contragredient CFT type setting, the full dual is used to deduce cofiniteness of ordinary modules in the inverse twisted sector from regularity.
Assume that both $g$-regularity and $g^{-1}$-regularity hold, and choose a nonzero irreducible ordinary $g$-twisted module $M$.
Both this module and its contragredient module $M'$ satisfy the required twisted $C_2$-cofiniteness condition.
Applying the twisted Nahm inequality to a full standard twisted intertwining operator of type $\binom{V'}{M\ M'}$ gives $C_2$-cofiniteness of $V'$; the isomorphism $V\simeq V'$ then gives $C_2$-cofiniteness of $V$.

Second, a unitary structure yields a nondegenerate invariant bilinear form and hence $V\simeq V'$.
After constructing a unitary structure invariant under the finite group $\langle g\rangle$, the corresponding antilinear involution commutes with $g$.
It induces an equivalence between the categories of weak twisted modules in the two inverse twisted sectors and preserves irreducibility, the ordinary condition, and direct sums, thereby transferring $g$-regularity to $g^{-1}$-regularity.
The two-sided criterion then applies. The proof can be summarized as follows:
\[
\begin{gathered}
 \text{unitary structure and finite-group unitarization}
 \ \Longrightarrow\ (g\text{-regular}\Rightarrow g^{-1}\text{-regular}),\\
 g\text{-regular}+g^{-1}\text{-regular}
 \ \xRightarrow{\text{full dual}}\ M,M'\text{ are twisted }C_2\text{-cofinite},\\
 \begin{gathered}
 \text{full standard twisted intertwining operator}\\
 \text{and the twisted Nahm inequality}
 \end{gathered}
 \ \Longrightarrow\ V'\text{ is }C_2\text{-cofinite},\\
 V'\text{ is }C_2\text{-cofinite}
 \ \xRightarrow{V\simeq V'}\ V\text{ is }C_2\text{-cofinite}.
\end{gathered}
\]

The paper is organized according to the preparations needed for this argument.
Section \ref{sec:prelim} recalls the basic definitions and known results.
Section \ref{sec:forms} discusses contragredient modules, invariant bilinear forms, and unitary structures, providing the foundations for the duality argument and the unitarization of finite groups.
Section \ref{sec:dual} uses the full dual to establish cofiniteness in the inverse twisted sector, and Section \ref{sec:paired} derives the two-sided regularity criterion.
Section \ref{sec:unitarize} constructs a unitary structure invariant under a finite group, and Section \ref{sec:main} establishes the antilinear transport and completes the proof of the main theorem.
Thus, Sections \ref{sec:forms}--\ref{sec:main} form the main line of the proof.
Section \ref{sec:example} gives an application of the main theorem. Finally, Section \ref{sec:counter} constructs a counterexample to the criterion under the CFT type hypothesis alone and discusses the remaining question for simple vertex operator algebras.

\Needspace{3\baselineskip}
\subsection{Acknowledgment}
The authors are grateful to Y.-T. Yu for his helpful comments on the preparation and revision of this paper. J.-C. Sun acknowledges support from the National Natural Science Foundation of China (Nos. 12071276, 11931009, and 12226402) and the Science and Technology Commission of Shanghai Municipality (No. 25ZR1401126).

\section{Preliminaries}\label{sec:prelim}
In this section, we fix the definitions and notation used throughout the paper.
We first recall the definitions of a vertex operator algebra, CFT type, and a vertex operator algebra automorphism, together with the eigenspace decomposition associated with a finite-order automorphism.
We then introduce weak, admissible, and ordinary twisted modules, together with $g$-rationality and $g$-regularity. Finally, we recall $C_2$-cofiniteness and its relations to rationality and regularity, providing the background for the subsequent dual constructions and cofiniteness arguments.

\Needspace{3\baselineskip}
\subsection{Vertex operator algebras and their automorphisms}\label{subsec:voa}
All vector spaces are over $\VOAComplex$.
We recall the definition of a vertex operator algebra following \cite{FHL,Kac,LL}.\par\nopagebreak[2]

\begin{definition}\label{def:voa}
A \emph{vertex operator algebra} is a quadruple $(V,Y,\one,\omega)$ consisting of a graded vector space
\[
 V=\bigoplus_{d\in\Z}V_d,\qquad
 \dim V_d<\infty,\qquad V_d=0\quad\text{for sufficiently negative }d,
\]
a linear map
\[
 \begin{aligned}
 Y(\cdot,z):V&\longrightarrow(\End V)[[z,z^{-1}]],\\
 u&\longmapsto Y(u,z)=\sum_{n\in\Z}u_nz^{-n-1},
 \end{aligned}
\]
a vacuum vector $\one\in V_0$, and a conformal vector $\omega\in V_2$, satisfying the following conditions.
\begin{enumerate}[label=(\arabic*)]
\item For any $u,v\in V$, we have $u_nv=0$ for sufficiently large $n$.
\item The vacuum and creation properties hold:
\[
 Y(\one,z)=\id_V,\qquad
 Y(u,z)\one\in V[[z]],\qquad
 \left.Y(u,z)\one\right|_{z=0}=u.
\]
\item For any $u,v\in V$, the Jacobi identity holds:
\begin{align*}
 &z_0^{-1}\delta\!\left(\frac{z_1-z_2}{z_0}\right)Y(u,z_1)Y(v,z_2)
 -z_0^{-1}\delta\!\left(\frac{z_2-z_1}{-z_0}\right)Y(v,z_2)Y(u,z_1)\\
 &\hspace{12mm}=
 z_2^{-1}\delta\!\left(\frac{z_1-z_0}{z_2}\right)Y(Y(u,z_0)v,z_2).
\end{align*}
Here $\delta(z)=\sum_{n\in\Z}z^n$, and each binomial is expanded in nonnegative integral powers of its second term.
\item Write
\[
 Y(\omega,z)=\sum_{n\in\Z}L(n)z^{-n-2},\qquad L(n)=\omega_{n+1}.
\]
There exists $c\in\VOAComplex$, called the \emph{central charge} of $V$, such that
\[
 [L(m),L(n)]=(m-n)L(m+n)
 +\frac{m^3-m}{12}\delta_{m+n,0}\,c\,\id_V
 ,\qquad m,n\in\Z.
\]
Moreover, $L(0)u=du$ for $u\in V_d$, and
\[
 Y(L(-1)u,z)=\frac{d}{dz}Y(u,z),\qquad u\in V.
\]
\end{enumerate}
For homogeneous $u\in V_d$, we write $\wt u=d$.
\end{definition}

\begin{remark}\label{rem:basic-identities}
The following standard identities from \cite{LL} will be used throughout the paper.
For homogeneous $u\in V_d$ and $n\in\Z$, we have
\begin{align}
 [L(0),u_n]&=(d-n-1)u_n,\label{eq:weight}\\
 Y(L(-1)u,z)&=\frac{d}{dz}Y(u,z).\label{eq:derivative}
\end{align}
\end{remark}

\par\Needspace{3\baselineskip}
For CFT type, we adopt the convention of \cite[Section 2]{ABD}; ideals and simplicity are understood as in \cite{LL}.\par\nopagebreak[2]

\begin{definition}\label{def:cft}
We say that $V$ is of \emph{CFT type} if $V_d=0$ for $d<0$ and $V_0=\VOAComplex\one$.
Simplicity is not included in this definition.
An \emph{ideal} is a subspace stable under all $u_n$ and the translation operator $L(-1)$; $V$ is \emph{simple} if its only ideals are $0,V$.
\end{definition}

\begin{definition}\label{def:automorphism}
An \emph{automorphism} of a vertex operator algebra $(V,Y,\one,\omega)$ is a complex-linear isomorphism $a:V\to V$ satisfying
\[
 \begin{aligned}
 a\one&=\one,\\
 a\omega&=\omega,\\
 a(u_nv)&=(au)_n(av),\qquad u,v\in V,\ n\in\Z.
 \end{aligned}
\]
These automorphisms form a group under composition, denoted by $\Aut(V)$.
\end{definition}

Since $a\omega=\omega$ and $L(n)=\omega_{n+1}$, every $a\in\Aut(V)$ commutes with all $L(n)$ and hence preserves each $V_d$.
For an automorphism $a$ satisfying $a^T=\id_V$, where $T\in\Z_{\geq1}$, we use the notation
\[
 V_a^{[\alpha]}=\{u\in V:au=e^{2\pi i\alpha}u\},
 \qquad \alpha\in\{0,\tfrac1T,\ldots,\tfrac{T-1}{T}\}.
\]
The subscript $a$ specifies the automorphism, and $\alpha$ in the superscript $[\alpha]$ is the representative modulo $\Z$ lying in $[0,1)$.
Since $X^T-1$ has no repeated roots, we have
\[
 V=\bigoplus_{r=0}^{T-1}V_a^{[\frac{r}{T}]}.
\]

\Needspace{3\baselineskip}
\subsection{Twisted modules and complete reducibility}\label{subsec:modules}
Fix a finite-order automorphism $g\in\Aut(V)$, and denote its order by $T$.
Weak twisted modules are defined as in \cite[Definition 3.1]{DLMtw}.\par\nopagebreak[2]

\begin{definition}\label{def:weak-twisted}
A \emph{weak $g$-twisted $V$-module} is a vector space $W$ equipped with a linear map
\[
 \begin{aligned}
 Y_W(\cdot,z):V&\longrightarrow(\End W)[[z^{\frac{1}{T}},z^{-\frac{1}{T}}]],\\
 u&\longmapsto Y_W(u,z)=\sum_{n\in\frac1T\Z}u_n^Wz^{-n-1},
 \end{aligned}
\]
such that, for any $u\in V_g^{[\alpha]}$, $v\in V$, and $w\in W$,
\begin{align*}
 &Y_W(u,z)=\sum_{n\in\alpha+\Z}u_n^Wz^{-n-1},\\
 &u_n^Ww=0\qquad\text{for sufficiently large }n\in\alpha+\Z,\\
 &Y_W(\one,z)=\id_W,
\end{align*}
and the twisted Jacobi identity holds:
\begin{align}
 &z_0^{-1}\delta\!\left(\frac{z_1-z_2}{z_0}\right)Y_W(u,z_1)Y_W(v,z_2)
 -z_0^{-1}\delta\!\left(\frac{z_2-z_1}{-z_0}\right)Y_W(v,z_2)Y_W(u,z_1)
 \notag\\
 &\hspace{12mm}=
 z_2^{-1}\left(\frac{z_1-z_0}{z_2}\right)^{-\alpha}
 \delta\!\left(\frac{z_1-z_0}{z_2}\right)
 Y_W(Y(u,z_0)v,z_2).\label{eq:twjacobi}
\end{align}
Here $\delta(z)=\sum_{n\in\Z}z^n$, and each binomial is expanded in nonnegative integral powers of its second term.
\end{definition}

A weak module is not required to carry any prescribed grading; in particular, $L_W(0)$ need not be semisimple or locally finite.
Identity \eqref{eq:weight} also holds on $W$.

\par\Needspace{3\baselineskip}
With the additional grading conditions of \cite[Definitions 3.2--3.3]{DLMtw}, weak twisted modules are called admissible or ordinary.\par\nopagebreak[2]

\begin{definition}\label{def:graded-twisted}
A weak $g$-twisted module $W$ is \emph{admissible} if it admits a compatible grading
\[
 W=\bigoplus_{s\in\frac1T\N}W(s),\qquad
 u_nW(s)\subseteq W(s+\wt u-n-1),
\]
for every homogeneous $u\in V$, $n\in\frac1T\Z$, and $s\in\frac1T\Z_{\geq0}$, where components with negative indices are understood to be zero.
Here $W(s)$ need not be finite-dimensional or an eigenspace of $L_W(0)$.

The module $W$ is \emph{ordinary} if
\[
 W=\bigoplus_{\lambda\in\VOAComplex}W_\lambda,\qquad
 L_W(0)|_{W_\lambda}=\lambda\id_{W_\lambda},\qquad \dim W_\lambda<\infty,
\]
and, for each fixed $\lambda$, we have $W_{\lambda+s}=0$ for sufficiently negative $s\in\frac1T\Z$.
\end{definition}

Following the terminology of \cite[Section 5]{BDM}, we use the term \emph{$g$-twisted sector} to refer to the class of $g$-twisted $V$-modules under consideration. The $g$-twisted and $g^{-1}$-twisted sectors are referred to as \emph{inverse twisted sectors}.

\par\Needspace{3\baselineskip}
Complete reducibility of the module classes defined above leads to the notions of $g$-rationality and $g$-regularity in \cite[Section 3]{DLMtw} and \cite[Section 3]{Yamauchi}, extending the untwisted notion of regularity in \cite{DLMreg}.\par\nopagebreak[2]

\begin{definition}
We say that $V$ is \emph{$g$-rational} if every admissible $g$-twisted module is a direct sum of irreducible admissible modules.
We say that $V$ is \emph{$g$-regular} if every weak $g$-twisted module is a direct sum of irreducible ordinary modules.
When $g=1$, these properties are called \emph{rationality} and \emph{regularity}, respectively.
\end{definition}

\par\Needspace{3\baselineskip}
For later use, the relations among these module classes and complete reducibility conditions are recorded below.\par\nopagebreak[2]

\begin{remark}\label{rem:module-relations}
\begin{enumerate}[label=(\arabic*)]
\item By \cite[Lemma 3.4]{DLMtw}, every ordinary $g$-twisted module admits a compatible admissible grading determined by its weights. Thus,
\[
 \begin{aligned}
 &\{\text{ordinary $g$-twisted modules}\}\\
 \subset\quad &\{\text{admissible $g$-twisted modules}\}\\
 \subset\quad &\{\text{weak $g$-twisted modules}\}.
 \end{aligned}
\]
The first inclusion is understood after choosing a compatible admissible grading.
\item By definition, $g$-regularity implies $g$-rationality.
\item By \cite[Theorem 8.1]{DLMtw}, if $V$ is $g$-rational, there are only finitely many isomorphism classes of irreducible admissible $g$-twisted $V$-modules, and every such module is ordinary.
\end{enumerate}
\end{remark}

\Needspace{3\baselineskip}
\subsection[\texorpdfstring{$C_2$}{C2}-cofiniteness and regularity]{\texorpdfstring{$C_2$-cofiniteness and regularity}{C2-cofiniteness and regularity}}\label{subsec:C2}
Introduced in \cite{Zhu}, $C_2$-cofiniteness concerns the dimension of the quotient defined below, whose Poisson algebra structure is described in \cite[Definition 2.16 and Proposition 4.16]{AM}.\par\nopagebreak[2]

\begin{definition}\label{def:C2}
Set
\[
 C_2(V)=\Span_\VOAComplex\{u_{-2}v:u,v\in V\},\qquad R_V=V/C_2(V).
\]
We say that $V$ is \emph{$C_2$-cofinite} if $\dim_\VOAComplex R_V<\infty$.
\end{definition}
By the derivative property,
\[
 (L(-1)^ju)_{-2}=(j+1)!u_{-j-2},\quad j\geq0,
\]
so $u_{-k}v\in C_2(V)$ for all $u,v\in V$ and $k\geq2$.
On $R_V$, the operation $[u][v]=[u_{-1}v]$ is a commutative associative multiplication, and $\{[u],[v]\}=[u_0v]$ is a Poisson bracket.
That is, the bracket is a Lie bracket satisfying the Leibniz rule with respect to the multiplication.

\par\Needspace{3\baselineskip}
The following results relate $C_2$-cofiniteness to rationality and regularity in the untwisted and twisted settings.\par\nopagebreak[2]
\begin{theorem}\label{thm:history}
\begin{enumerate}[label=(\arabic*)]
\item \cite[Theorem 3.8]{Li}: every regular vertex operator algebra is $C_2$-cofinite.
\item \cite[Theorem 4.5]{ABD}: a vertex operator algebra of CFT type is regular if and only if it is rational and $C_2$-cofinite.
\item \cite[Theorem 3.7]{Yamauchi}: for a vertex operator algebra of CFT type, $C_2$-cofiniteness and $g$-rationality imply $g$-regularity for any finite-order automorphism $g$.
\item \cite[Theorem 4.5 and Corollary 4.6]{YS}: for finite-order inner automorphisms $g=\sigma_h=e^{-2\pi i h_0}$ satisfying the hypotheses recalled in Section \ref{subsec:related-work}, $g$-regularity of a vertex operator algebra of CFT type is equivalent to the conjunction of $g$-rationality and $C_2$-cofiniteness.
\item \cite[Theorem 1.3]{SZ}: a classically free, $\N$-graded rational vertex operator algebra is $C_2$-cofinite. Together with \cite[Theorem 4.5]{ABD}, this implies that rationality and regularity are equivalent for classically free vertex operator algebras of CFT type.
\end{enumerate}
\end{theorem}

\section{Dual modules, invariant bilinear forms, and unitary structures}\label{sec:forms}
We now begin to establish the structural results needed for the proof of Theorem \ref{thm:main-intro}.
We first introduce contragredient modules and their relation to invariant bilinear forms, and then prove the simplicity, self-contragredience, and adjoint formula for automorphisms that follow from a unitary structure.
The dual construction is used in the cofiniteness arguments in Sections \ref{sec:dual}--\ref{sec:paired}, while the adjoint formula is used in the unitarization of finite groups in Section \ref{sec:unitarize}.
Throughout this section, $V$ remains a vertex operator algebra of CFT type, and $g\in\Aut(V)$ has order $T$.

\Needspace{3\baselineskip}
\subsection{The full dual, restricted dual, and contragredient modules}
Let $W=\bigoplus_{\lambda\in\VOAComplex}W_\lambda$ be an ordinary $g$-twisted module.
Its \emph{full dual} and \emph{restricted dual} are, respectively,
\[
 W^*=\Hom_\VOAComplex(W,\VOAComplex)=\prod_{\lambda\in\VOAComplex}W_\lambda^*,\qquad
 W'=\bigoplus_{\lambda\in\VOAComplex}W_\lambda^*,
\]
where $W_\lambda^*=\Hom_\VOAComplex(W_\lambda,\VOAComplex)$, and $W'$ is naturally embedded in $W^*$ by extending each functional to be zero on the other weight spaces.
We denote the natural pairing by $\langle f,w\rangle=f(w)$.
Both duals are algebraic; no topological completion is involved.

\par\Needspace{3\baselineskip}
Ordinary twisted modules admit the contragredient construction of \cite[Proposition 2.3]{LS}, with the following properties.\par\nopagebreak[2]

\begin{theorem}\label{thm:contra}
Let $W$ be an ordinary $g$-twisted module.
For $u\in V$, $f\in W'$, and $w\in W$, the action defined by
\begin{equation}\label{eq:contra}
 \langle Y_{W'}(u,z)f,w\rangle
 =\bigl\langle f,Y_W\bigl(e^{zL(1)}(-z^{-2})^{L(0)}u,z^{-1}\bigr)w\bigr\rangle
\end{equation}
makes $W'$ an ordinary $g^{-1}$-twisted module, called the \emph{contragredient module} of $W$.
The natural map $W\to W''$ is a module isomorphism; moreover, $W$ is irreducible if and only if $W'$ is irreducible.
\end{theorem}

\begin{remark}\label{rem:contra-modes}
Theorem \ref{thm:contra} extends the contragredient construction of \cite[Theorem 5.2.1]{FHL} to twisted modules. Expanding \eqref{eq:contra} clarifies the formal operations and the origin of the inverse twist.

Here the operators $L(0),L(1)$ act on $V$, whereas $Y_W$ acts on $W$.
For homogeneous $u\in V_d$, we have $(-z^{-2})^{L(0)}u=(-1)^dz^{-2d}u$.
Since $L(1)^ju\in V_{d-j}$, the CFT type assumption implies $L(1)^ju=0$ whenever $j>d$.
Thus
\[
 e^{zL(1)}(-z^{-2})^{L(0)}u
 =(-1)^d\sum_{j=0}^{d}\frac{z^{j-2d}}{j!}L(1)^ju
\]
is a finite Laurent polynomial.
This shows that the operation on the first input in \eqref{eq:contra} is well-defined; since $d\in\Z$, no additional choice of a branch of a complex power is required for $(-z^{-2})^{L(0)}$.
Substitution of this finite sum into the vertex operator gives
\[
 Y_W\bigl(e^{zL(1)}(-z^{-2})^{L(0)}u,z^{-1}\bigr)
 =(-1)^d\sum_{j=0}^{d}\frac1{j!}
   \sum_{n\in\frac1T\Z}(L(1)^ju)_n z^{n+j-2d+1}.
\]
For general $u$, we extend linearly over its finitely many homogeneous components.

Write $Y_{W'}(u,z)=\sum_{m\in\frac1T\Z}u_m'z^{-m-1}$.
Comparing coefficients of $z^{-m-1}$ in the preceding expression, we obtain $n=2d-j-m-2$ from $n+j-2d+1=-m-1$, and hence
\begin{equation}\label{eq:dual-mode}
 \langle u_m'f,w\rangle
 =(-1)^d\sum_{j=0}^{d}\frac1{j!}
   \langle f,(L(1)^ju)_{2d-j-m-2} w\rangle.
\end{equation}
If $u\in V_g^{[\alpha]}$, then $g$ commutes with $L(1)$, so the nonzero modes on the right satisfy $2d-j-m-2\in\alpha+\Z$.
This is equivalent to $m\in-\alpha+\Z$, precisely the mode-index convention adopted here for a $g^{-1}$-twisted module.
Thus the inverse twist results from the combined effect of the full expression $e^{zL(1)}(-z^{-2})^{L(0)}$ and the substitution $z\mapsto z^{-1}$.

Taking $u=\omega$ and using $L(1)\omega=0$, we further obtain
\[
 \langle L_{W'}(n)f,w\rangle=\langle f,L_W(-n)w\rangle.
\]
In particular, $W_\lambda^*$ is the weight-$\lambda$ space of $W'$.
Since every $W_\lambda$ is finite-dimensional, the natural pairing gives $W''=\bigoplus_{\lambda\in\VOAComplex} W_\lambda^{**}\simeq W$.
This natural identification is compatible with the module actions.
Preservation of irreducibility is included in Theorem \ref{thm:contra}; the twisted Jacobi identity follows by transposing the opposite Jacobi identity in \cite[(2.16), Lemma 2.6]{LS}.
\end{remark}

\Needspace{3\baselineskip}
\subsection{Invariant bilinear forms and self-contragredience}
Invariant bilinear forms are studied in \cite{LiForm}; the convention below is also given in \cite[Section 4.3, (78)]{CKLW}.\par\nopagebreak[2]

\begin{definition}
A \emph{bilinear form} is a map $B:V\times V\to\VOAComplex$ that is complex-linear in both variables.
The form $B$ is called \emph{invariant} if, for any $u,v,w\in V$,
\begin{equation}\label{eq:bilinear}
 B(Y(u,z)v,w)
 =B\bigl(v,Y\bigl(e^{zL(1)}(-z^{-2})^{L(0)}u,z^{-1}\bigr)w\bigr)
\end{equation}
holds coefficientwise.
The form $B$ is called \emph{nondegenerate} if $B(v,V)=0$ implies $v=0$ and $B(V,w)=0$ implies $w=0$.
The form $B$ is called \emph{normalized} if $B(\one,\one)=1$.
\end{definition}

\par\Needspace{3\baselineskip}
The correspondence in \cite[Section 4.3, (80)--(81)]{CKLW} between invariant bilinear forms and homomorphisms into the contragredient module gives the following equivalence.\par\nopagebreak[2]

\begin{proposition}\label{prop:forms-dual}
Let $V$ be a vertex operator algebra of CFT type.
For each invariant bilinear form $B$ on $V$, define
\[
 \begin{gathered}
 \Phi_B:V\longrightarrow V',\\
 \langle\Phi_B(v),w\rangle=B(v,w),\mathrlap{\qquad v,w\in V.}
 \end{gathered}
\]
The assignment $B\longmapsto\Phi_B$ is a linear isomorphism from the space of invariant bilinear forms on $V$ onto $\Hom_V(V,V')$.
Its inverse is $\Phi\longmapsto B_\Phi$, where $B_\Phi(v,w)=\langle\Phi(v),w\rangle$.
Under this correspondence, $B$ is nondegenerate if and only if $\Phi_B$ is a $V$-module isomorphism.
In particular, a nondegenerate invariant bilinear form on $V$ exists if and only if $V\simeq V'$ as $V$-modules.
\end{proposition}
\begin{proof}
Let $B$ be an invariant bilinear form.
Taking $u=\omega$ in \eqref{eq:bilinear} and comparing coefficients gives
\[
 B(L(n)v,w)=B(v,L(-n)w).
\]
Taking $n=0$, we obtain $(d-e)B(v,w)=0$ for $v\in V_d$ and $w\in V_e$, so distinct weight spaces are $B$-orthogonal.
Since each $v\in V$ has only finitely many homogeneous components, the functional $B(v,-)$ belongs to $V'$, and $\Phi_B:V\to V'$ is therefore a well-defined linear map.
By \eqref{eq:contra} and \eqref{eq:bilinear},
\begin{align*}
 \langle\Phi_B(Y(u,z)v),w\rangle
 &=B(Y(u,z)v,w)\\
 &=B\bigl(v,Y\bigl(e^{zL(1)}(-z^{-2})^{L(0)}u,z^{-1}\bigr)w\bigr)\\
 &=\langle Y_{V'}(u,z)\Phi_B(v),w\rangle.
\end{align*}
Thus $\Phi_B$ is a $V$-module homomorphism.
Conversely, if $\Phi:V\to V'$ is a module homomorphism, then
\[
 \begin{aligned}
 B_\Phi(Y(u,z)v,w)
 &=\langle Y_{V'}(u,z)\Phi(v),w\rangle\\
 &=B_\Phi\bigl(v,Y\bigl(e^{zL(1)}(-z^{-2})^{L(0)}u,z^{-1}\bigr)w\bigr),
 \end{aligned}
\]
so $B_\Phi$ is invariant.
Both correspondences are linear and are inverse to each other.

If $B$ is nondegenerate, orthogonality of the weight spaces shows that $B|_{V_d\times V_d}$ is nondegenerate for every $d$.
Thus $\Phi_B|_{V_d}:V_d\to V_d^*$ is an isomorphism between finite-dimensional spaces, and hence $\Phi_B:V\to V'$ is also an isomorphism.
Conversely, a module isomorphism $\Phi:V\to V'$ induces an isomorphism $V_d\to V_d^*$ on each weight space, so $B_\Phi$ is nondegenerate.
This also proves the asserted equivalence between existence of the form and $V\simeq V'$.
\end{proof}

\begin{definition}
If the adjoint module $V$ is isomorphic to its contragredient module $V'$, then $V$ is called \emph{self-contragredient}, or \emph{self-dual}.
Here self-duality refers to this module isomorphism.
\end{definition}

\par\Needspace{3\baselineskip}
We now record the following consequences of \cite[Theorem 3.1]{LiForm} and \cite[Proposition 4.6~(iv), Corollary 4.11]{CKLW}.\par\nopagebreak[2]

\begin{lemma}\label{lem:forms}
Let $V$ be a vertex operator algebra of CFT type.
An invariant bilinear form on it is uniquely determined by $B(\one,\one)$.
If a normalized nondegenerate invariant bilinear form exists, then $V$ is simple and self-contragredient, and every $a\in\Aut(V)$ preserves the form, that is, $B(au,av)=B(u,v)$ for $u,v\in V$.
\end{lemma}
\begin{proof}
Let $u,v\in V_d$.
Set the second input in \eqref{eq:bilinear} equal to $\one$ and take the coefficient of $z^0$.
Using $u_{-1}\one=u$ and expanding the right-hand side as in the preceding subsection, we obtain
\begin{equation}\label{eq:form-vacuum}
 B(u,v)=(-1)^d\sum_{j=0}^{d}\frac1{j!}
 B\bigl(\one,(L(1)^ju)_{2d-j-1}v\bigr).
\end{equation}
Each vector $(L(1)^ju)_{2d-j-1}v$ has weight
\[
 (d-j)+d-(2d-j-1)-1=0,
\]
and hence belongs to $V_0=\VOAComplex\one$.
The right-hand side of \eqref{eq:form-vacuum} is therefore determined by $B(\one,\one)$.
Together with the vanishing of pairings between distinct weights, this proves uniqueness.

Now assume that $B$ is nondegenerate.
If $J$ is a proper ideal, then $J$ is stable under $L(0)$ and hence graded by weights.
Moreover, $J\cap V_0=0$; otherwise $\one\in J$, and $u=u_{-1}\one$ would imply $J=V$.
For homogeneous $v\in J\cap V_d$ and $u\in V_d$, every vector $(L(1)^ju)_{2d-j-1}v$ in \eqref{eq:form-vacuum} belongs to $J\cap V_0$ and is therefore zero.
Together with orthogonality of the weight spaces, this gives $B(V,J)=0$.
Nondegeneracy implies $J=0$, so $V$ is simple.
Self-contragredience follows from Proposition \ref{prop:forms-dual}.

Finally, suppose that $B$ is normalized.
For $a\in\Aut(V)$, set $B_a(u,v)=B(au,av)$.
Since $a$ preserves all vertex operator algebra products and commutes with $L(0),L(1)$, identity \eqref{eq:bilinear} also holds for $B_a$.
Moreover, $a\one=\one$ implies $B_a(\one,\one)=1$.
Uniqueness gives $B_a=B$, that is, $B(au,av)=B(u,v)$.
\end{proof}

\par\Needspace{3\baselineskip}
Besides uniqueness, invariant bilinear forms satisfy the following symmetry, normalization, and existence properties.\par\nopagebreak[2]

\begin{remark}\label{rem:invariant-form-facts}
\begin{enumerate}[label=(\arabic*)]
\item By \cite[Proposition 2.6]{LiForm}, every invariant bilinear form is symmetric, that is, $B(u,v)=B(v,u)$ for all $u,v\in V$; see also \cite[Proposition 4.6~(i)]{CKLW}.
\item For a vertex operator algebra of CFT type, every nondegenerate invariant bilinear form $B$ can be normalized.
Indeed, if $B(\one,\one)=0$, then $V_0=\VOAComplex\one$ and the orthogonality of weight spaces in the proof of Proposition \ref{prop:forms-dual} imply $B(\one,V)=0$, contradicting nondegeneracy.
Thus $B(\one,\one)\neq0$, and $B/B(\one,\one)$ is a normalized nondegenerate invariant bilinear form.
\item By \cite[Theorem 3.1]{LiForm}, the restriction map $B\longmapsto B(\one,-)|_{V_0}$ induces a natural linear isomorphism between the space of invariant bilinear forms and $(V_0/L(1)V_1)^*$; see also \cite[Proposition 4.6~(ii)]{CKLW}.
Since $L(1)V_1\subseteq V_0=\VOAComplex\one$, a vertex operator algebra of CFT type admits a nonzero invariant bilinear form if and only if $L(1)V_1=0$.
\end{enumerate}
In the next subsection, we construct the required nondegenerate invariant bilinear form directly from a unitary structure.
\end{remark}

\Needspace{3\baselineskip}
\subsection{Hermitian forms, PCT operators, and unitary structures}
For Hermitian forms and their associated operators, we use the following terminology, consistent with \cite[Sections 6A and 7A--7D]{Ax}.\par\nopagebreak[2]

\begin{definition}
A \emph{Hermitian form} on $V$ is a sesquilinear map $\HH:V\times V\to\VOAComplex$, that is, complex-linear in the first variable and conjugate-linear in the second, which additionally satisfies $\HH(u,v)=\overline{\HH(v,u)}$ for all $u,v\in V$.
The form $\HH$ is called \emph{positive definite} if $\HH(u,u)>0$ for every nonzero $u$, and \emph{normalized} if $\HH(\one,\one)=1$.
\end{definition}

\begin{definition}\label{def:Hermitian-operators}
Let $\HH$ be a positive-definite Hermitian form on $V$.
For a linear operator $A:V\to V$, an \emph{adjoint} with respect to $\HH$ is a linear operator $A^\dagger:V\to V$ such that
\[
 \HH(Au,v)=\HH(u,A^\dagger v),\qquad u,v\in V.
\]
Such an operator is unique whenever it exists, by positive definiteness of $\HH$.
\begin{enumerate}[label=(\arabic*)]
\item If
\[
 \HH(Au,v)=\HH(u,Av),\qquad u,v\in V,
\]
then $A$ is called a \emph{Hermitian operator} (or \emph{self-adjoint operator}) with respect to $\HH$, that is, $A^\dagger=A$.
\item If $A$ is Hermitian and
\[
 \HH(Au,u)>0,\qquad 0\neq u\in V,
\]
then $A$ is called a \emph{positive-definite Hermitian operator} with respect to $\HH$.
On a finite-dimensional Hermitian space, this is equivalent to $A$ being represented in some $\HH$-orthonormal basis by a diagonal matrix whose diagonal entries are all positive real numbers.
\item If $A$ is invertible and
\[
 \HH(Au,Av)=\HH(u,v),\qquad u,v\in V,
\]
then $A$ is called a \emph{unitary operator} with respect to $\HH$.
Under the invertibility assumption, this is equivalent to the existence of $A^\dagger$ with $A^\dagger=A^{-1}$, or, equivalently, $A^\dagger A=\id_V$.
\end{enumerate}
\end{definition}

\begin{remark}\label{rem:graded-positive}
Suppose that the spaces $V_d$ in $V=\bigoplus_{d\geq0}V_d$ are mutually $\HH$-orthogonal and that $A$ preserves every $V_d$.
Then $A$ is a positive-definite Hermitian operator with respect to $\HH$ if and only if its restriction $A|_{V_d}$ to every nonzero $V_d$ has this property.
This is the formulation on individual homogeneous subspaces used in Section \ref{sec:unitarize}.
\end{remark}

Hermitian pairings involving formal series will always be interpreted coefficientwise.
For example, for a formal series $\sum_{n\in\Z}v_nz^n$ with $v_n\in V$, we set
\[
 \HH\Bigl(u,\sum_{n\in\Z} v_nz^n\Bigr)=\sum_{n\in\Z}\HH(u,v_n)z^n.
\]
Thus conjugate-linearity acts on the complex scalars in the vector coefficients, while the formal variable $z$ itself is left unchanged.

\par\Needspace{3\baselineskip}
With the convention on sesquilinearity fixed above, unitarity is defined as in \cite[Definition 2.2]{DLunit} and \cite[Section 5.1]{CKLW}.\par\nopagebreak[2]

\begin{definition}\label{def:unitary}
A \emph{unitary structure} on $V$ is a pair $(\HH,\theta)$, where $\HH$ is a normalized positive-definite Hermitian form and $\theta:V\to V$ is an antilinear vertex operator algebra involution. Explicitly, for $\lambda,\mu\in\VOAComplex$, $u,v\in V$, and $n\in\Z$,
\[
 \begin{aligned}
 \theta(\lambda u+\mu v)&=\overline\lambda\,\theta u+\overline\mu\,\theta v,\\
 \theta^2&=\id_V,\\
 \theta\one&=\one,\\
 \theta\omega&=\omega,\\
 \theta(u_nv)&=(\theta u)_n(\theta v).
 \end{aligned}
\]
In addition, the pair satisfies the invariance identity
\[
 \HH(Y(u,z)v,w)
 =\HH\bigl(v,Y\bigl(e^{zL(1)}(-z^{-2})^{L(0)}\theta u,z^{-1}\bigr)w\bigr)
\]
for all $u,v,w\in V$.
The operator $\theta$ is called the \emph{PCT operator}.
A vertex operator algebra equipped with a unitary structure is called \emph{unitary}.
\end{definition}

\begin{remark}\label{rem:unitary-modes}
As in \cite[Section 5.1, (84)--(86)]{CKLW}, invariance is equivalent to the adjoint formula \eqref{eq:unitarymodes} for the modes. Since $\theta$ preserves $\omega$, it commutes with every $L(n)$ and hence preserves each $V_d$.
Comparing coefficients in the preceding identity as in \eqref{eq:dual-mode} gives
\begin{equation}\label{eq:unitarymodes}
 u_n^\dagger=(-1)^d\sum_{j=0}^{d}\frac1{j!}
 (L(1)^j\theta u)_{2d-j-n-2},\qquad u\in V_d.
\end{equation}
Conversely, the adjoint formula \eqref{eq:unitarymodes} for all homogeneous $u$ implies the formal identity in the definition.
\end{remark}

\par\Needspace{3\baselineskip}
A unitary structure has the following consequences for the grading and invariant bilinear form \cite[Section 5.1, Propositions 5.1 and 5.3]{CKLW}, and for adjoints of automorphisms \cite[Appendix A]{CGGH}.\par\nopagebreak[2]

\begin{proposition}\label{prop:unitaryprops}
Let $V$ be a unitary vertex operator algebra of CFT type with unitary structure $(\HH,\theta)$.
Then the following hold.
\begin{enumerate}[label=(\arabic*)]
\item $L(n)^\dagger=L(-n)$, distinct $V_d$ are $\HH$-orthogonal, and $L(1)V_1=0$.
\item $B(u,v)=\HH(u,\theta v)$ is a normalized nondegenerate invariant bilinear form, and $\theta$ is antiunitary, that is, $\HH(\theta u,\theta v)=\overline{\HH(u,v)}$.
\item $V$ is simple and self-contragredient.
\item For every $a\in\Aut(V)$, the adjoint exists and satisfies
\begin{equation}\label{eq:adjointAut}
 a^\dagger=\theta a^{-1}\theta\in\Aut(V).
\end{equation}
In particular, $a$ is unitary with respect to $\HH$ if and only if $a\theta=\theta a$.
\end{enumerate}
\end{proposition}
\begin{proof}
Taking $u=\omega$ in \eqref{eq:unitarymodes} and using $\theta\omega=\omega$, $L(1)\omega=0$, and $\omega_{n+1}=L(n)$, we obtain $L(n)^\dagger=L(-n)$.
In particular, $L(0)$ is self-adjoint; for $v\in V_d$ and $w\in V_e$, this gives $(d-e)\HH(v,w)=0$, so distinct weight spaces are orthogonal.
If $v\in V_1$, then $L(1)v\in V_0=\VOAComplex\one$, and
\[
 \HH(L(1)v,\one)=\HH(v,L(-1)\one)=0.
\]
Since $\HH(\one,\one)=1$, we obtain $L(1)v=0$, proving (1).

Since $\HH$ is conjugate-linear in the second variable and $\theta$ is antilinear, $B(u,v)=\HH(u,\theta v)$ is complex-linear in both variables.
Bijectivity of $\theta$ and positive definiteness of $\HH$ imply that both the left and right radicals of $B$ are zero; moreover, $B(\one,\one)=\HH(\one,\one)=1$.
For homogeneous $u\in V_d$, identity \eqref{eq:unitarymodes} gives
\begin{align*}
 B(u_nv,w)
 &=\HH(u_nv,\theta w)
  =\HH(v,u_n^\dagger\theta w)\\
 &=(-1)^d\sum_{j=0}^{d}\frac1{j!}
   \HH\bigl(v,(L(1)^j\theta u)_{2d-j-n-2}\theta w\bigr)\\
 &=(-1)^d\sum_{j=0}^{d}\frac1{j!}
   B\bigl(v,(L(1)^ju)_{2d-j-n-2}w\bigr).
\end{align*}
The last step uses the compatibility of $\theta$ with $L(1)$ and all vertex operator algebra products.
This is precisely the coefficient form of \eqref{eq:bilinear}, so $B$ is invariant.
By the symmetry in Remark \ref{rem:invariant-form-facts}~(1),
\[
 \HH(\theta u,\theta v)
 =B(\theta u,v)=B(v,\theta u)
 =\HH(v,u)=\overline{\HH(u,v)}.
\]
Thus $\theta$ is antiunitary, proving (2).
Part (3) now follows from Lemma \ref{lem:forms}.

Finally, by Lemma \ref{lem:forms}, every $a\in\Aut(V)$ preserves $B$, so
\[
 \begin{aligned}
 \HH(au,v)=B(au,\theta v)=B(u,a^{-1}\theta v)=\HH(u,\theta a^{-1}\theta v).
 \end{aligned}
\]
This proves both existence of the adjoint and formula \eqref{eq:adjointAut}.
As the composition of two antilinear maps, $\theta a^{-1}\theta$ is complex-linear; it preserves the vacuum, the conformal vector, and all products, and hence belongs to $\Aut(V)$.
Thus unitarity of $a$ is equivalent to $a^\dagger=a^{-1}$, or $\theta a^{-1}\theta=a^{-1}$, which in turn is equivalent to $a\theta=\theta a$.
\end{proof}

\par\Needspace{3\baselineskip}
Positivity also constrains the central charge, but unitarity alone does not imply the finiteness conditions considered here.\par\nopagebreak[2]

\begin{remark}\label{rem:c0}
\begin{enumerate}[label=(\arabic*)]
\item A unitary structure also directly constrains the central charge.
From $L(2)L(-2)\one=(c/2)\one$, we obtain
\[
 \begin{aligned}
 \HH(\omega,\omega)=\HH(L(-2)\one,L(-2)\one)=\HH(\one,L(2)L(-2)\one)=\frac{\overline c}{2}.
 \end{aligned}
\]
The left-hand side is a nonnegative real number and is strictly positive when $\omega\neq0$.
Hence $c\in\R_{\geq0}$, with $c>0$ when $\omega\neq0$.
This necessary condition will be used in Section \ref{sec:counter} to rule out a unitary structure on the counterexample constructed there.
\item Unitarity alone implies neither rationality nor $C_2$-cofiniteness.
For example, for any real $c\geq1$, the simple Virasoro vertex operator algebra $L(c,0)$ is unitary, but is neither rational nor $C_2$-cofinite \cite[Theorem 4.2 and Remark 4.3]{DLunit}.
\end{enumerate}
\end{remark}

Thus a unitary structure provides the nondegenerate invariant bilinear form, self-contragredience, and antilinear involution $\theta$ needed below.
In the next section, we first use \eqref{eq:contra} to study the full dual of a twisted module and thereby show that regularity controls cofiniteness in the inverse twisted sector.

\section{Twisted module constructions in the full dual and cofiniteness}\label{sec:dual}
In this section, we prove that $g$-regularity implies $C_n^{g^{-1}}$-cofiniteness of every ordinary $g^{-1}$-twisted module, where $n\geq2$.
Following \cite[Sections 2--3]{Li}, we construct the largest subspace of the full dual on which lower truncation holds and show that it carries a weak twisted module structure. The $L(0)$-semisimplicity supplied by regularity then identifies this subspace with the restricted dual.
The argument in \cite{YS} deducing cofiniteness by comparing eigenspaces in dual spaces follows the same approach; here we work directly with the dual action of a weak twisted module.

Fix a vertex operator algebra $V$ of CFT type, an automorphism $\sigma$ satisfying $\sigma^T=\id_V$, and a weak $\sigma$-twisted module $W$.
Unless otherwise stated, no grading on $W$ is assumed.
We retain the eigenspace notation $V_\sigma^{[\alpha]}$ from Subsection \ref{subsec:voa}, where $\alpha\in\{0,\tfrac1T,\ldots,\tfrac{T-1}{T}\}$.
By Definition \ref{def:weak-twisted}, the mode indices of $u\in V_\sigma^{[\alpha]}$ on $W$ lie in $\alpha+\Z$.
Since $\sigma$ commutes with $L(0)$, every $u\in V$ is a finite sum of homogeneous $\sigma$-eigenvectors.

\Needspace{3\baselineskip}
\subsection{Twisted \texorpdfstring{$C_n$}{Cn}-subspaces and their properties}\label{subsec:Cn}
For finite-order automorphisms, the twisted $C_n$-subspaces considered in \cite[Definition 5.1]{CS}, \cite[Definition 2.1]{Tan}, and \cite[Definition 3.1]{HN} take the following form.\par\nopagebreak[2]

\begin{definition}\label{def:twisted-Cn}
Let $\alpha$ range over $\{0,\tfrac1T,\ldots,\tfrac{T-1}{T}\}$.
For an integer $n\geq2$, define
\begin{equation}\label{eq:Cn}
 C_n^\sigma(W)=\Span_\VOAComplex\{u_{\alpha-n}w:
 u\in \bigl(\bigoplus_{d>0}V_d\bigr)\cap V_\sigma^{[\alpha]},\
 0\leq\alpha<1,\ w\in W\}.
\end{equation}
We say that $W$ is \emph{$C_n^\sigma$-cofinite} if $\dim_\VOAComplex W/C_n^\sigma(W)<\infty$.
\end{definition}

\par\Needspace{3\baselineskip}
Definition \ref{def:twisted-Cn}, together with the derivative and weight identities in Remark \ref{rem:basic-identities}, yields the following elementary properties.\par\nopagebreak[2]

\begin{proposition}\label{prop:Cn-properties}
Let $W$ be a weak $\sigma$-twisted $V$-module, and let $n\geq2$ be an integer.
Then the following properties hold.
\begin{enumerate}[label=(\arabic*)]
\item If $\sigma=1$, $W=V$, and $n=2$, then $C_2^1(V)=C_2(V)$, where the right-hand side is defined in Definition \ref{def:C2}.
\item For any $u\in \bigl(\bigoplus_{d>0}V_d\bigr)\cap V_\sigma^{[\alpha]}$, we have
\begin{equation}\label{eq:negativeCn}
 u_{\alpha-n-j}W\subseteq C_n^\sigma(W),\qquad j\in\N.
\end{equation}
\item If $W$ is ordinary, then $C_n^\sigma(W)$ is graded by $L(0)$-weights, namely,
\[
 C_n^\sigma(W)=\bigoplus_{\lambda\in\VOAComplex}
       \bigl(C_n^\sigma(W)\cap W_\lambda\bigr).
\]
\end{enumerate}
\end{proposition}
\begin{proof}
(1) When $\sigma=1$, only the eigenspace corresponding to $\alpha=0$ can be nonzero.
Since $V_0=\VOAComplex\one$ and $\one_{-2}=0$, restricting the first input in the definition of $C_2(V)$ to $\bigoplus_{d>0}V_d$ does not change its linear span. Thus $C_2^1(V)=C_2(V)$.

(2) The analogue of \eqref{eq:derivative} on the weak module $W$ gives, for $u\in V_\sigma^{[\alpha]}$ and $t\in\alpha+\Z$,
\[
 (L(-1)u)_t=-t\,u_{t-1}.
\]
Since $L(-1)$ preserves the $\sigma$-eigenvalue, repeated application of this identity gives
\[
 (L(-1)^ju)_{\alpha-n}
 =\left(\prod_{i=0}^{j-1}(n+i-\alpha)\right)u_{\alpha-n-j},
 \qquad j\in\N.
\]
When $u\in \bigl(\bigoplus_{d>0}V_d\bigr)\cap V_\sigma^{[\alpha]}$, the vector $L(-1)^ju$ still belongs to $\bigl(\bigoplus_{d>0}V_d\bigr)\cap V_\sigma^{[\alpha]}$.
Moreover, $n\geq2$ and $0\leq\alpha<1$ imply that every factor in the product is nonzero.
Thus \eqref{eq:Cn} implies \eqref{eq:negativeCn}.

(3) Suppose that $W$ is ordinary.
For $u\in V_d\cap V_\sigma^{[\alpha]}$ and $w\in W_\lambda$, the analogue of \eqref{eq:weight} on $W$ gives
\[
 u_{\alpha-n}w\in W_{\lambda+d-\alpha+n-1}.
\]
Decomposing $u,w$ in \eqref{eq:Cn} into their respective weight components shows that $C_n^\sigma(W)$ is spanned by homogeneous vectors, and the asserted direct sum decomposition follows.
The assertion is only that this subspace is graded by $L(0)$-weights; it is not required to be a $V$-submodule.
\end{proof}

\Needspace{3\baselineskip}
\subsection{The maximal weak twisted module in the full dual}
Following the notation in \cite[(2.5), (2.9)]{Li}, define the transpose action on the full dual $W^*=\Hom_\VOAComplex(W,\VOAComplex)$ coefficientwise by
\[
 \langle Y_W^{*}(u,z)f,w\rangle
 =\bigl\langle f,Y_W\bigl(e^{zL(1)}(-z^{-2})^{L(0)}u,z^{-1}\bigr)w\bigr\rangle,
 \qquad f\in W^*,\ w\in W.
\]
Write $Y_W^{*}(u,z)=\sum_{m\in\frac1T\Z}u_m^{*} z^{-m-1}$ and $Y_W^{*}(\omega,z)=\sum_{k\in\Z}L^{*}(k)z^{-k-2}$.
The finite expansion used to derive \eqref{eq:dual-mode} in Section \ref{sec:forms} does not depend on a grading of $W$ and therefore applies here as well.
In particular, when $u\in V_\sigma^{[\alpha]}$, only $m\in-\alpha+\Z$ occur.
Although every $u_m^{*}$ is a linear operator on $W^*$, an arbitrary $f\in W^*$ need not satisfy $u_m^{*} f=0$ for sufficiently large $m$.
\par\Needspace{3\baselineskip}
Imposing lower truncation gives the following twisted analogue of $D(W)$ in \cite[Definition 2.4]{Li}.\par\nopagebreak[2]

\begin{definition}\label{def:full-dual-truncation}
Let $W$ be a weak $\sigma$-twisted $V$-module. Define
\begin{equation}\label{eq:D}
 D_\sigma(W)=\bigl\{f\in W^*:
 \text{for every }u\in V,\ \exists N(u,f)\in\R,
 \ u_m^{*} f=0\text{ for }m\geq N(u,f)\bigr\}.
\end{equation}
Here $m$ ranges over $\frac1T\Z$.
Equivalently, for every $u\in V$, we have $Y_W^{*}(u,z)f\in W^*((z^{\frac{1}{T}}))$, that is, the powers of $z^{\frac{1}{T}}$ are bounded below.
\end{definition}

Since $u_m^{*} f=0$ is an equality in $W^*$, the same truncation bound must work for all $w\in W$.
Taking the maximum of the truncation bounds for finitely many functionals also shows that $D_\sigma(W)$ is a linear subspace of $W^*$.

\par\Needspace{3\baselineskip}
By means of the opposite Jacobi identity in \cite[(2.16), Lemma 2.6]{LS}, the constructions of \cite[Lemma 2.7, Propositions 2.8, 2.10 and 3.6]{Li} extend to the present twisted setting as follows.\par\nopagebreak[2]

\begin{proposition}\label{lem:full-dual}
Let $W$ be a weak $\sigma$-twisted module.
Then $D_\sigma(W)$ is stable under all modes of $Y_W^{*}$, and the restricted action makes $D_\sigma(W)$ a weak $\sigma^{-1}$-twisted module.
For every integer $n\geq2$, identify $(W/C_n^\sigma(W))^*$ with a subspace of $W^*$ through the transpose of the quotient map. Then
\begin{equation}\label{eq:annihilator}
 (W/C_n^\sigma(W))^*\subseteq D_\sigma(W).
\end{equation}
If $W$ is ordinary, then $W'\subseteq D_\sigma(W)$, and, for every $\lambda\in\VOAComplex$,
\[
 \ker\bigl(L^{*}(0)-\lambda\id_{D_\sigma(W)}\bigr)=W_\lambda^*.
\]
Consequently, the linear span of all $L^{*}(0)$-eigenvectors in $D_\sigma(W)$ is precisely $W'$.
\end{proposition}
\begin{proof}
We verify, in order, mode stability, the weak twisted module axioms, \eqref{eq:annihilator}, and the equality of eigenspaces in the ordinary case.

\emph{(1) Mode stability.}
For $u\in V_d\cap V_\sigma^{[\alpha]}$, extracting coefficients from the definition gives
\begin{equation}\label{eq:dual-full-modes}
 \langle u_m^{*} f,w\rangle
 =(-1)^d\sum_{j=0}^{d}\frac1{j!}
 \langle f,(L(1)^ju)_{2d-j-m-2}w\rangle,
 \qquad m\in-\alpha+\Z.
\end{equation}
This sum is finite, so its right-hand side is defined for arbitrary $f\in W^*$ and $w\in W$.

By \cite[(2.16), Lemma 2.6]{LS}, taking the residue with respect to $z_0$ in the Jacobi identity satisfied by
$Y_W\bigl(e^{zL(1)}(-z^{-2})^{L(0)}u,z^{-1}\bigr)$
and then transposing coefficientwise gives
\[
 [u_m^{*},v_r^{*}]
 =\sum_{i=0}^{K}\binom mi(u_iv)_{m+r-i}^{*}.
\]
Here $u\in V_\sigma^{[\alpha]}$, $v\in V_\sigma^{[\beta]}$, $m\in-\alpha+\Z$, and $r\in-\beta+\Z$, and $K\in\N$ is chosen so that $u_iv=0$ for $i>K$.
This commutator formula holds on the whole of $W^*$: the products of the two operators and the sum on the right are defined coefficientwise, and the number of terms on the right is determined by $u,v$, independently of $m,r,f$.
Its derivation uses only the finite relation obtained after taking the residue and does not presuppose lower truncation for $W^*$.

Now fix $f\in D_\sigma(W)$ and $v,r$.
For a given $u$, the definition of $D_\sigma(W)$ allows us to choose real numbers $N_0,N_i$ such that
\[
 u_m^{*} f=0,\quad m\geq N_0,\qquad
 (u_iv)_t^{*} f=0,\quad t\geq N_i,\quad 0\leq i\leq K.
\]
If $u_iv=0$, the corresponding $N_i$ may be chosen arbitrarily.
When
\[
 m\geq\max\{N_0,N_i-r+i:0\leq i\leq K\},
\]
the commutator formula gives
\[
 u_m^{*}(v_r^{*} f)
 =v_r^{*}(u_m^{*} f)
  +\sum_{i=0}^{K}\binom mi(u_iv)_{m+r-i}^{*} f=0.
\]
Hence $v_r^{*} f\in D_\sigma(W)$.
For general $u,v$, a finite decomposition into $\sigma$-eigenvectors proves stability of $D_\sigma(W)$ under all modes.

\emph{(2) The weak twisted module axioms.}
After restricting $Y_W^{*}$ to $D_\sigma(W)$, stability from the first step ensures that every coefficient still takes values in this space, while \eqref{eq:D} gives lower truncation.
Moreover, $e^{zL(1)}(-z^{-2})^{L(0)}\one=\one$ implies $Y_W^{*}(\one,z)=\id_{D_\sigma(W)}$.

It remains to verify the twisted Jacobi identity.
Fix $u\in V_\sigma^{[\alpha]}$ and $v\in V_\sigma^{[\beta]}$.
By \cite[(2.16), Lemma 2.6]{LS}, the following identity holds on $W$:
\[
\begin{aligned}
 &z_0^{-1}\delta\!\left(\frac{z_1-z_2}{z_0}\right)
 Y_W\bigl(e^{z_2L(1)}(-z_2^{-2})^{L(0)}v,z_2^{-1}\bigr)
 Y_W\bigl(e^{z_1L(1)}(-z_1^{-2})^{L(0)}u,z_1^{-1}\bigr)\\
 &\quad-z_0^{-1}\delta\!\left(\frac{z_2-z_1}{-z_0}\right)
 Y_W\bigl(e^{z_1L(1)}(-z_1^{-2})^{L(0)}u,z_1^{-1}\bigr)
 Y_W\bigl(e^{z_2L(1)}(-z_2^{-2})^{L(0)}v,z_2^{-1}\bigr)\\
 &=z_2^{-1}\left(\frac{z_1-z_0}{z_2}\right)^\alpha
 \delta\!\left(\frac{z_1-z_0}{z_2}\right)
 Y_W\bigl(e^{z_2L(1)}(-z_2^{-2})^{L(0)}Y(u,z_0)v,z_2^{-1}\bigr).
\end{aligned}
\]
We use the same binomial expansion convention as in \eqref{eq:twjacobi}, and the iterate term is interpreted coefficientwise in $Y(u,z_0)v$.

Fix $f\in D_\sigma(W)$.
In the twisted Jacobi identity to be proved, every coefficient of the two product terms, when applied to $f$, is a finite sum, because $u_m^{*} f$ and $v_m^{*} f$ vanish for sufficiently large $m$.
The corresponding sums in the iterate term are finite because $u_kv=0$ for sufficiently large $k$.
Stability established in the preceding step ensures that these coefficients belong to $D_\sigma(W)$, so they may be paired term by term with any $w\in W$.

By the definition of the transpose action, coefficientwise we have
\[
\begin{aligned}
 &\langle Y_W^{*}(u,z_1)Y_W^{*}(v,z_2)f,w\rangle\\
 &=\Bigl\langle f,
 Y_W\bigl(e^{z_2L(1)}(-z_2^{-2})^{L(0)}v,z_2^{-1}\bigr)
 Y_W\bigl(e^{z_1L(1)}(-z_1^{-2})^{L(0)}u,z_1^{-1}\bigr)w
 \Bigr\rangle.
\end{aligned}
\]
The other two terms satisfy, respectively,
\[
\begin{aligned}
 &\langle Y_W^{*}(v,z_2)Y_W^{*}(u,z_1)f,w\rangle\\
 &=\Bigl\langle f,
 Y_W\bigl(e^{z_1L(1)}(-z_1^{-2})^{L(0)}u,z_1^{-1}\bigr)
 Y_W\bigl(e^{z_2L(1)}(-z_2^{-2})^{L(0)}v,z_2^{-1}\bigr)w
 \Bigr\rangle
\end{aligned}
\]
and
\[
\begin{aligned}
 \langle Y_W^{*}(Y(u,z_0)v,z_2)f,w\rangle
 &=\sum_{q\in\Z}z_0^{-q-1}
   \langle Y_W^{*}(u_qv,z_2)f,w\rangle\\
 &=\sum_{q\in\Z}z_0^{-q-1}
   \Bigl\langle f,
   Y_W\bigl(e^{z_2L(1)}(-z_2^{-2})^{L(0)}(u_qv),z_2^{-1}\bigr)w
   \Bigr\rangle\\
 &=\Bigl\langle f,
   Y_W\bigl(e^{z_2L(1)}(-z_2^{-2})^{L(0)}Y(u,z_0)v,z_2^{-1}\bigr)w
   \Bigr\rangle.
\end{aligned}
\]
Thus pairing the desired identity coefficientwise with $w$ gives precisely the pairing of \cite[(2.16)]{LS}, applied to $w$, with $f$.
Since $w\in W$ is arbitrary, nondegeneracy of the natural pairing yields the twisted Jacobi identity on $D_\sigma(W)$.
The assertion for general $u,v\in V$ follows by linearity.

Therefore $(D_\sigma(W),Y_W^{*})$ satisfies all the axioms of a weak $\sigma^{-1}$-twisted module in Definition \ref{def:weak-twisted}.

\emph{(3) Inclusion of the dual of the quotient.}
Let $q:W\to W/C_n^\sigma(W)$ be the quotient map.
Its transpose $q^*$ is injective and identifies the full dual of the quotient with the annihilator
\[
 (W/C_n^\sigma(W))^*
 =\{f\in W^*:f(C_n^\sigma(W))=0\}.
\]
Take $f$ in this annihilator and $u\in V_d\cap V_\sigma^{[\alpha]}$.
We prove the following explicit truncation bound:
\[
 u_m^{*} f=0
 \quad\text{for }m\in-\alpha+\Z,\qquad
 m\geq 2d+n-2-\alpha.
\]
Set $\ell=m-(2d+n-2-\alpha)\in\N$.
The original module index in the $j$-th term of \eqref{eq:dual-full-modes} is
\[
 2d-j-m-2=\alpha-n-j-\ell.
\]
If $L(1)^ju$ has positive weight, it still belongs to $V_\sigma^{[\alpha]}$, and \eqref{eq:negativeCn} gives
\[
 (L(1)^ju)_{\alpha-n-j-\ell}W\subseteq C_n^\sigma(W).
\]
Thus this term is annihilated by $f$.
If $L(1)^ju$ has weight zero and is nonzero, it belongs to $\VOAComplex\one$, so $\alpha=0$.
In this case, the index satisfies $-n-j-\ell\leq-2$, while every mode of the vacuum other than the $(-1)$-mode is zero.
Terms corresponding to the zero vector are also zero.
Thus every term in the finite sum vanishes for all $w\in W$, giving $u_m^{*} f=0$.
A general $u$ has only finitely many homogeneous eigencomponents, and it suffices to take the maximum of their truncation bounds.
Hence $f\in D_\sigma(W)$, proving \eqref{eq:annihilator}.
This step corresponds to the comparison between finite-codimensional subspaces and the full dual in \cite[Proposition 3.6]{Li}.

\emph{(4) Eigenspaces in the ordinary case.}
Now suppose that $W=\bigoplus_{\mu\in\VOAComplex}W_\mu$ is ordinary.
By Theorem \ref{thm:contra}, the contragredient action on $W'$ satisfies lower truncation and agrees with the restriction of $Y_W^{*}$, so $W'\subseteq D_\sigma(W)$.
Taking $u=\omega$ gives
\[
 \langle L^{*}(0)f,w\rangle=\langle f,L_W(0)w\rangle.
\]
If $L^{*}(0)f=\lambda f$ for $f\in D_\sigma(W)$, then, for any $w\in W_\mu$,
\[
 \lambda\langle f,w\rangle
 =\langle L^{*}(0)f,w\rangle
 =\mu\langle f,w\rangle.
\]
Thus $f$ vanishes on all weight spaces with $\mu\neq\lambda$, that is, $f\in W_\lambda^*$.
Conversely, extending a functional in $W_\lambda^*$ by zero on the other weight spaces gives an element $f\in W'\subseteq D_\sigma(W)$ satisfying $L^{*}(0)f=\lambda f$.
This proves the asserted equality of eigenspaces, and hence
\[
 \bigoplus_{\lambda\in\VOAComplex}
 \ker\bigl(L^{*}(0)-\lambda\id_{D_\sigma(W)}\bigr)
 =\bigoplus_{\lambda\in\VOAComplex}W_\lambda^*=W'.
\]
This comparison is the same as the dual eigenspace argument in \cite[Proposition 2.10]{Li} and \cite{YS}.
\end{proof}

If $U\subseteq W^*$ is a weak $\sigma^{-1}$-twisted module under the above transpose action, its lower truncation axiom gives $f\in U\Rightarrow f\in D_\sigma(W)$ for each vector, and hence $U\subseteq D_\sigma(W)$.
Therefore $D_\sigma(W)$ is the largest subspace of $W^*$ carrying a weak $\sigma^{-1}$-twisted module structure under this transpose action.

\Needspace{3\baselineskip}
\subsection{Twisted regularity and cofiniteness in the inverse twisted sector}
To pass from the preceding twisted module construction to cofiniteness, we use the dual-quotient criterion in \cite[proof of Proposition 3.7]{Li} and \cite[proof of Theorem 4.5]{YS}. Let $W=\bigoplus_{\lambda\in\VOAComplex}W_\lambda$, with each $W_\lambda$ finite-dimensional, and let $U\subseteq W$ be a graded subspace. Identifying $(W/U)^*$ with the annihilator of $U$ in $W^*$ via the transpose of the quotient map, we have
\[
 \dim W/U<\infty
 \quad\Longleftrightarrow\quad
 (W/U)^*\subseteq W'.
\]

\par\Needspace{3\baselineskip}
Combined with Proposition \ref{lem:full-dual}, this criterion gives the following cofiniteness result in the inverse twisted sector.\par\nopagebreak[2]

\begin{theorem}\label{thm:reverse}
Let $V$ be a vertex operator algebra of CFT type, let $g$ be a finite-order automorphism, and suppose that $V$ is $g$-regular.
Then, for every ordinary $g^{-1}$-twisted module $W$ and every integer $n\geq2$,
\[
 \dim W/C_n^{g^{-1}}(W)<\infty.
\]
\end{theorem}
\begin{proof}
Take $\sigma=g^{-1}$ in Proposition \ref{lem:full-dual}.
Then $D_{g^{-1}}(W)$ is a weak $g$-twisted module.
By $g$-regularity, there exist irreducible ordinary $g$-twisted modules $M_i$ such that
\[
 D_{g^{-1}}(W)\simeq\bigoplus_{i\in I}M_i.
\]
This isomorphism is compatible with the action of $L(0)$.
Each $M_i$ is the direct sum of its $L(0)$-eigenspaces, and the above module decomposition is also a direct sum.
Hence every vector in $D_{g^{-1}}(W)$ is a finite sum of $L^{*}(0)$-eigenvectors.
The equality of eigenspaces in Proposition \ref{lem:full-dual} gives
\[
 D_{g^{-1}}(W)
 =\bigoplus_{\lambda\in\VOAComplex}W_\lambda^*=W'.
\]
By \eqref{eq:annihilator} in the same proposition, for every $n\geq2$ we also have
\[
 (W/C_n^{g^{-1}}(W))^*\subseteq D_{g^{-1}}(W)=W'.
\]
By Proposition \ref{prop:Cn-properties}~(3), $C_n^{g^{-1}}(W)$ is graded by weights, while ordinariness of $W$ ensures finite dimensionality of every weight space.
Applying the preceding linear algebra fact to $U=C_n^{g^{-1}}(W)$ gives $\dim W/C_n^{g^{-1}}(W)<\infty$.
\end{proof}

This theorem does not require $V$ to be simple, self-contragredient, or unitary, nor does it require $W$ to be irreducible.
The direction of the twist is determined by the $\sigma^{-1}$-twisted structure on $D_\sigma(W)$:
\[
 \begin{aligned}
 g\text{-regular}
 &\Longrightarrow C_n^{g^{-1}}\text{-cofiniteness of ordinary }g^{-1}\text{-twisted modules},\\
 g^{-1}\text{-regular}
 &\Longrightarrow C_n^g\text{-cofiniteness of ordinary }g\text{-twisted modules}.
 \end{aligned}
\]
In the next section, we use these two directions separately to obtain cofiniteness of both input modules of a full standard twisted intertwining operator.

\section{Twisted intertwining operators and a two-sided regularity criterion}\label{sec:paired}
The preceding section shows that $g$-regularity and $g^{-1}$-regularity each control cofiniteness in the inverse twisted sector.
In the self-contragredient case, we apply these cofiniteness results to an irreducible ordinary twisted module and its contragredient. A full standard twisted intertwining operator and the twisted Nahm inequality then yield $C_2$-cofiniteness of $V$, giving the two-sided regularity criterion in Theorem \ref{thm:paired}.

\Needspace{3\baselineskip}
\subsection{Twisted intertwining operators and their coefficient images}\label{subsec:intertwining}
Write
\[
 \VOAComplex\{z\}=\left\{\sum_{\lambda\in\VOAComplex}a_\lambda z^\lambda:
 a_\lambda\in\VOAComplex\right\}.
\]
For a complex vector space $W$, similarly set
\[
 W\{z\}=\left\{\sum_{\lambda\in\VOAComplex}c_\lambda z^\lambda:
 c_\lambda\in W\right\}.
\]
These series are understood formally, with arbitrary complex exponents.

\par\Needspace{3\baselineskip}
Twisted intertwining operators are understood in the formal-variable sense of \cite[Definition 4.1]{LS}.\par\nopagebreak[2]

\begin{definition}\label{def:twisted-IO}
Let $g_1,g_2\in\Aut(V)$ commute, and choose positive integers $T_1,T_2$ such that $g_1^{T_1}=g_2^{T_2}=\id_V$.
Let $W_1,W_2,W_3$ be a weak $g_1$-twisted $V$-module, a weak $g_2$-twisted $V$-module, and a weak $g_1g_2$-twisted $V$-module, respectively.
A \emph{twisted intertwining operator} of type $\binom{W_3}{W_1\ W_2}$ is a linear map
\[
 \begin{gathered}
 \mathcal Y:W_1\longrightarrow\Hom(W_2,W_3)\{z\},\\
 \mathcal Y(w_1,z)w_2=\sum_{n\in\VOAComplex}(w_1)_n w_2\,z^{-n-1},
 \end{gathered}
\]
satisfying the following three conditions.
\begin{enumerate}[label=\textup{(\roman*)}]
\item \emph{Lower truncation.}
For any $w_1\in W_1$, $w_2\in W_2$, and $h\in\VOAComplex$, there exists a real number $N$ such that
\[
 (w_1)_{h+t}w_2=0,\qquad t\in\Q,\ t\geq N.
\]
Here $N$ may depend on $w_1,w_2,h$.
\item \emph{Twisted Jacobi identity.}
For $v\in V_{g_1}^{[\alpha]}\cap V_{g_2}^{[\beta]}$, $\alpha\in\tfrac1{T_1}\Z\cap[0,1)$, $\beta\in\tfrac1{T_2}\Z\cap[0,1)$, and $w_1\in W_1$, we have
\begin{align*}
 &z_0^{-1}\left(\frac{z_1-z_2}{z_0}\right)^\alpha
 \delta\!\left(\frac{z_1-z_2}{z_0}\right)
 Y_{W_3}(v,z_1)\mathcal Y(w_1,z_2)\\
 &\quad-e^{\pi i\alpha}z_0^{-1}
 \left(\frac{z_2-z_1}{z_0}\right)^\alpha
 \delta\!\left(\frac{z_2-z_1}{-z_0}\right)
 \mathcal Y(w_1,z_2)Y_{W_2}(v,z_1)\\
 &=z_2^{-1}\left(\frac{z_1-z_0}{z_2}\right)^{-\beta}
 \delta\!\left(\frac{z_1-z_0}{z_2}\right)
 \mathcal Y(Y_{W_1}(v,z_0)w_1,z_2).
\end{align*}
Binomials are expanded in nonnegative integral powers of the second variable, and $(-1)^\alpha=e^{\pi i\alpha}$, consistently with the convention in \cite[(4.5)]{LS}.
\item \emph{$L(-1)$-derivative property.}
For any $w_1\in W_1$,
\[
 \mathcal Y(L_{W_1}(-1)w_1,z)=\frac{d}{dz}\mathcal Y(w_1,z).
\]
\end{enumerate}
All twisted intertwining operators of type $\binom{W_3}{W_1\ W_2}$ form a complex vector space under coefficientwise addition and scalar multiplication, denoted by
\[
 I\binom{W_3}{W_1\ W_2}.
\]
\end{definition}

\par\Needspace{3\baselineskip}
Surjectivity in \cite[before Proposition 3.5]{HN} is expressed through the following coefficient image.\par\nopagebreak[2]

\begin{definition}\label{def:full-IO}
Let $\mathcal Y$ be a twisted intertwining operator of type $\binom{W_3}{W_1\ W_2}$.
Its \emph{coefficient image} is defined by
\[
 \operatorname{Im}_{\rm coeff}\mathcal Y
 =\Span\{(w_1)_n w_2:w_1\in W_1,\ w_2\in W_2,\ n\in\VOAComplex\}\subseteq W_3.
\]
We call $\mathcal Y$ \emph{full}, or \emph{surjective}, if $\operatorname{Im}_{\rm coeff}\mathcal Y=W_3$.
Thus all coefficients span the target module; no assertion is made about surjectivity of a pointwise map obtained by fixing $z$.
Moreover, $\operatorname{Im}_{\rm coeff}\mathcal Y$ is a $g_1g_2$-twisted $V$-submodule of $W_3$, as in the case without logarithmic terms of \cite[Proposition 3.14]{YZ}.
\end{definition}

\Needspace{3\baselineskip}
\subsection{The twisted Nahm inequality for lower-bounded ordinary twisted modules}
For ordinary modules, the lower-boundedness condition in \cite[Definition 2.1]{HN} reduces to the following requirement on weights.\par\nopagebreak[2]

\begin{definition}\label{def:lower-bounded}
Let $M=\bigoplus_{\lambda\in\VOAComplex}M_\lambda$ be an ordinary twisted $V$-module.
We call $M$ \emph{lower-bounded} if there exists $b_M\in\R$ such that
\[
 M_\lambda=0\qquad\text{for }\Re\lambda<b_M.
\]
That is, the real parts of the weights of all nonzero weight spaces have a common lower bound.
\end{definition}

\par\Needspace{3\baselineskip}
For lower-bounded ordinary modules, the twisted Nahm inequality of \cite[Theorem 4.1]{HN} takes the following form.\par\nopagebreak[2]

\begin{theorem}\label{thm:nahm}
Let $g_1,g_2\in\Aut(V)$ be commuting automorphisms of finite order.
Let $W_1$ and $W_2$ be lower-bounded ordinary $g_1$-twisted and $g_2$-twisted $V$-modules, respectively.
If $W_3$ is a lower-bounded ordinary $g_1g_2$-twisted module and there exists a full twisted intertwining operator of type $\binom{W_3}{W_1\ W_2}$, then, for integers $p,q\geq2$,
\[
 \dim W_3/C_{\min(p,q)}^{g_1g_2}(W_3)
 \leq\dim W_1/C_p^{g_1}(W_1)\cdot\dim W_2/C_q^{g_2}(W_2),
\]
provided that both dimensions on the right are finite.
\end{theorem}
In what follows, we use only the case $p=q=2$ and $g_2=g_1^{-1}$.

\begin{remark}\label{rem:nahm-specialization}
We explain how the definitions and hypotheses above correspond to those in \cite[Theorem 4.1]{HN}.
\begin{enumerate}[label=\textup{(\arabic*)}]
\item \emph{Modules and lower-boundedness.}
By assumption, $W_1,W_2,W_3$ are lower-bounded ordinary modules and hence lower-bounded generalized modules with semisimple $L(0)$-action.
In particular, $W_1$ and $W_2$ satisfy the input-module hypotheses of \cite[Theorem 4.1]{HN}.
The lower bound on the weights of $W_3$ ensures the truncation condition used in the comparison of intertwining operators below.
\item \emph{Definitions of intertwining operators.}
Under these hypotheses, Definition \ref{def:twisted-IO} is equivalent to the definition of a logarithmic twisted intertwining operator in \cite[Definition 2.3]{HN}.
Semisimplicity of finite-order automorphisms and the formal delta identities identify the two twisted Jacobi identities, and both use the branch convention $(-1)^\alpha=e^{\pi i\alpha}$.
Taking $v=\omega$ in the Jacobi identity and using the derivative property gives the $L(0)$-commutator and $L(-1)$-commutator required there.
Since $L(0)$ acts semisimply on each of $W_1,W_2,W_3$, the $L(0)$-commutator forces all positive powers of $\log z$ to vanish and gives, for homogeneous $w_1\in W_1$ and $w_2\in W_2$,
\[
 \wt((w_1)_nw_2)=\wt w_1+\wt w_2-n-1
 \qquad\text{if }(w_1)_nw_2\neq0.
\]
The lower bound on the weights of $W_3$ implies $(w_1)_nw_2=0$ for sufficiently large $\Re n$.
A finite homogeneous decomposition for general $w_1,w_2$ then gives the truncation condition on the real parts of the exponents required in \cite{HN}.
\item \emph{Cofiniteness and surjectivity.}
The $C_n^g$-subspace in \eqref{eq:Cn} agrees in this setting with the $C_n$-subspace in \cite[Definition 3.1]{HN}, and fullness in Definition \ref{def:full-IO} is precisely the surjectivity condition used there.
Thus \cite[Theorem 4.1]{HN} applies directly and yields the stated inequality.
\end{enumerate}
This application does not require $V$ to be assumed $C_2$-cofinite in advance; the required cofiniteness of the two input modules will follow from the results of Section \ref{sec:dual}.
\end{remark}

\Needspace{3\baselineskip}
\subsection{Full standard twisted intertwining operators}
A standard twisted intertwining operator constructed in \cite{LS} provides the full intertwining operator required below.\par\nopagebreak[2]

\begin{lemma}\label{lem:eval}
If $V$ is simple and of CFT type, $g$ has finite order, and $M$ is a nonzero irreducible ordinary $g$-twisted module, then there exists a full twisted intertwining operator
\[
 \mathcal E\text{ of type }\binom{V'}{M\ M'}.
\]
\end{lemma}
\begin{proof}
By \cite[after Remark 4.18 and before Theorem 4.19]{LS}, for an irreducible ordinary $g$-twisted module $M$,
\[
 \dim I\binom{V'}{M\ M'}=1.
\]
We may therefore choose a nonzero operator $\mathcal E$ in this space.
An explicit construction of a standard intertwining operator of this type is also given in \cite[(4.49)--(4.50) and the paragraph after (4.50)]{LS}; the Jacobi identity for this operator uses the same branch convention as ours.

By the observation in Definition \ref{def:full-IO}, $\operatorname{Im}_{\rm coeff}\mathcal E$ is a nonzero $V$-submodule of $V'$.
Since $V$ is simple, Theorem \ref{thm:contra} implies that $V'$ is irreducible.
Hence $\operatorname{Im}_{\rm coeff}\mathcal E=V'$, so $\mathcal E$ is full.
\end{proof}
\Needspace{3\baselineskip}
\subsection{A two-sided regularity criterion in the self-contragredient case}
By \cite[Theorem 4.1]{Hex}, for every finite-order automorphism $g$ there exists a nonzero lower-bounded generalized $g$-twisted module, and hence a nonzero weak $g$-twisted module. We use only the nonvanishing assertion; the existence of an irreducible ordinary module then follows from the decomposition supplied by $g$-regularity.

\par\Needspace{3\baselineskip}
Combining Theorem \ref{thm:reverse} with the full standard twisted intertwining operator and \cite[Theorem 4.1]{HN} gives the two-sided criterion below.\par\nopagebreak[2]

\begin{theorem}\label{thm:paired}
Let $V$ be a self-contragredient vertex operator algebra of CFT type, and let $g$ have finite order.
If $V$ is both $g$-regular and $g^{-1}$-regular, then $V$ is $C_2$-cofinite.
For any nonzero irreducible ordinary $g$-twisted module $M$, we have
\begin{equation}\label{eq:bound}
 \dim V/C_2(V)
 \leq \dim M/C_2^g(M)\cdot\dim M'/C_2^{g^{-1}}(M')<\infty.
\end{equation}
\end{theorem}
\begin{proof}
Since $V$ is self-contragredient, Proposition \ref{prop:forms-dual} and Remark \ref{rem:invariant-form-facts}~(2) give a normalized nondegenerate invariant bilinear form on $V$.
Lemma \ref{lem:forms} therefore implies that $V$ is simple.
A nonzero weak $g$-twisted module exists by \cite[Theorem 4.1]{Hex}, so $g$-regularity ensures the existence of a nonzero irreducible ordinary $g$-twisted module.
Let $M$ be any such module.
Its contragredient $M'$ is an ordinary $g^{-1}$-twisted module.

Applying Theorem \ref{thm:reverse} to $g^{-1}$-regularity gives $\dim M/C_2^g(M)<\infty$.
Applying the same theorem to $g$-regularity gives $\dim M'/C_2^{g^{-1}}(M')<\infty$.
It remains to verify lower-boundedness.
Since $M$ is irreducible, any nonzero weight vector generates $M$, and the module version of \eqref{eq:weight} places all its weights in a single $\frac1T\Z$-coset, where $T$ is the order of $g$.
The lower truncation condition on weights in Definition \ref{def:graded-twisted} therefore gives a common lower bound for their real parts.
The contragredient module $M'$ has the same weights as $M$, so it is lower-bounded as well.
Moreover, $V'$ is an ordinary untwisted module with nonnegative integral weights and is thus lower-bounded.
Applying Theorem \ref{thm:nahm} with $W_1=M$, $W_2=M'$, and $W_3=V'$ to the full twisted intertwining operator of Lemma \ref{lem:eval}, we obtain
\[
 \dim V'/C_2^1(V')\leq
 \dim M/C_2^g(M)\cdot\dim M'/C_2^{g^{-1}}(M').
\]
Finally, the $V$-module isomorphism $\varphi:V\to V'$ satisfies $\varphi(u_{-2}v)=u_{-2}\varphi(v)$ for all $u,v\in V$. Since $\varphi$ is surjective, $V_0=\VOAComplex\one$, and $\one_{-2}=0$, it maps $C_2(V)$ onto $C_2^1(V')$. Thus $\varphi$ induces an isomorphism $V/C_2(V)\simeq V'/C_2^1(V')$, yielding \eqref{eq:bound}.
\end{proof}

\begin{remark}\label{rem:paired-hypotheses}
The final use of self-contragredience in the proof is essential: in general, finite codimension of $C_2^1(V')$ does not automatically imply finite codimension of $C_2(V)$ by ordinary linear duality.
Similarly, cofiniteness of $M'$ cannot replace cofiniteness of $M$; the twisted Nahm inequality requires both inputs.
\end{remark}

\section{Unitary structures invariant under finite automorphism groups}\label{sec:unitarize}
To apply Theorem \ref{thm:paired} to the main theorem, it remains to deduce $g^{-1}$-regularity from $g$-regularity.
The main result of this section is that every finite automorphism group of a unitary vertex operator algebra of CFT type preserves a unitary structure.
Applying this result to $\langle g\rangle$ makes the corresponding PCT operator commute with $g$, providing the condition needed for the antilinear transport in Section \ref{sec:main}.
To prove this result, we first show that positive-definite automorphisms are closed under real powers and the geometric mean introduced in \cite{ALM}, and then construct a Hermitian form and a PCT operator compatible with the group action.

Fix a unitary vertex operator algebra $(V,\HH,\theta)$ of CFT type throughout this section.
By Proposition \ref{prop:unitaryprops}, the spaces $V_d$ are mutually $\HH$-orthogonal, and the adjoint of every $a\in\Aut(V)$ satisfies $a^\dagger=\theta a^{-1}\theta\in\Aut(V)$.
We call a vertex operator algebra automorphism that is positive-definite Hermitian with respect to $\HH$ in the sense of Definition \ref{def:Hermitian-operators} a \emph{positive-definite automorphism}.
Since vertex operator algebra automorphisms preserve each $V_d$, positivity can be checked on individual homogeneous subspaces by Remark \ref{rem:graded-positive}.
The spectral decompositions, real powers, and geometric means below are constructed on the finite-dimensional Hermitian spaces $V_d$, and the corresponding operators on $V$ are then defined through the direct sum $V=\bigoplus_{d\geq0}V_d$.
All limits are likewise understood separately on each $V_d$.

\Needspace{3\baselineskip}
\subsection{Real powers and binary geometric means of positive-definite automorphisms}
For a positive-definite automorphism $A$, $t\in\R$ and $d \geq 0$, define by spectral decomposition
\[
 A^t|_{V_d}=\sum_{\lambda\in\operatorname{Spec}(A|_{V_d})}
 \lambda^t E_{d,\lambda},
\]
where $E_{d,\lambda}$ is the corresponding orthogonal spectral projection.

\par\Needspace{3\baselineskip}
Positive-definite automorphisms are closed under real powers by \cite[Appendix A, before Proposition A.1]{CGGH}. Together with the binary geometric mean in \cite[Section 2]{ALM}, this gives the following closure properties.\par\nopagebreak[2]

\begin{lemma}\label{lem:positive}
Let $A,B\in\Aut(V)$ be positive-definite automorphisms.
Then $A^t$ is a positive-definite automorphism for every $t\in\R$, and
\begin{equation}\label{eq:binarymean}
 A\#B=A^{\frac{1}{2}}(A^{-\frac{1}{2}}BA^{-\frac{1}{2}})^{\frac{1}{2}}A^{\frac{1}{2}}
\end{equation}
is also a positive-definite automorphism.
\end{lemma}
\begin{proof}
Take homogeneous eigenvectors $u,v$ such that $Au=\lambda u$ and $Av=\mu v$.
For any $n\in\Z$, the condition $A\in\Aut(V)$ gives
\[
 A(u_nv)=(Au)_n(Av)=\lambda\mu\,u_nv.
\]
Thus, whether or not $u_nv$ is zero, we have
\[
 A^t(u_nv)=(\lambda\mu)^t u_nv
          =(A^tu)_n(A^tv),
\]
where we have used $\lambda,\mu>0$ and $t\in\R$.
Each $V_d$ is spanned by eigenvectors of $A$, and $V$ is the direct sum of these spaces, so this identity holds for arbitrary $u,v\in V$.
Since $A$ fixes $\one,\omega$, so does $A^t$; its inverse is $A^{-t}$.
By spectral decomposition, every $A^t|_{V_d}$ is a positive-definite Hermitian operator.
Together with Remark \ref{rem:graded-positive}, this shows that $A^t$ is a positive-definite automorphism.

Set $C=A^{-\frac{1}{2}}BA^{-\frac{1}{2}}$.
The preceding result gives $C\in\Aut(V)$.
Moreover, $C^\dagger=C$, and, for every $0\neq v\in V$,
\[
 \HH(Cv,v)=\HH(BA^{-\frac{1}{2}}v,A^{-\frac{1}{2}}v)>0.
\]
Hence $C$ is a positive-definite automorphism, as is its square root $C^{\frac{1}{2}}$.
Expression \eqref{eq:binarymean} is a composition of three vertex operator algebra automorphisms, and the same positivity calculation shows that $A^{\frac{1}{2}}C^{\frac{1}{2}}A^{\frac{1}{2}}$ is a positive-definite Hermitian operator.
Therefore $A\#B$ is also a positive-definite automorphism.
\end{proof}

\Needspace{3\baselineskip}
\subsection{Geometric means of positive-definite automorphisms}
To specify the convergence used below, we recall the standard operator norm on a finite-dimensional Hermitian space \cite[Section 6A and (7.88)--(7.89)]{Ax}.\par\nopagebreak[2]

\begin{definition}\label{def:operator-norm}
A \emph{Hermitian space} is a complex vector space equipped with a positive-definite Hermitian form.
Let $E$ be a nonzero finite-dimensional Hermitian space, with Hermitian form denoted by $\HH$.
For $v\in E$, write $\|v\|_{\HH}=\sqrt{\HH(v,v)}$ for the norm induced by $\HH$.
The \emph{operator norm} of a linear operator $T:E\to E$ is defined by
\[
 \|T\|_{\mathrm{op}}
 =\sup_{\substack{v\in E\\\|v\|_{\HH}=1}}\|Tv\|_{\HH}.
\]
A sequence of operators $T_k$ is said to converge to $T$ in operator norm if $\|T_k-T\|_{\mathrm{op}}\to0$.
By $\|(T_k-T)v\|_{\HH}\leq\|T_k-T\|_{\mathrm{op}}\|v\|_{\HH}$, this implies $T_kv\to Tv$ for every $v\in E$.
\end{definition}

On each nonzero $V_d$, we use the Hermitian structure given by the restriction of $\HH$ and denote the corresponding operator norm by $\|\cdot\|_{\mathrm{op},d}$.
All operator convergence in this section is understood separately on each $V_d$; uniformity in $d$ is not required.

The following theorem recalls the recursive geometric mean of \cite[Definition 3.1]{ALM} and its convergence, permutation invariance, and congruence invariance \cite[Theorem 3.2, Properties P3 and P6]{ALM}.
For the recursive formulation below, set $G_1(A)=A$ and $G_2(A,B)=A\#B$.

\begin{theorem}\label{thm:ALM}
Let $N\geq2$ be an integer, and let $A_1,\ldots,A_N$ be positive-definite Hermitian operators on the same finite-dimensional Hermitian space.
For $N\geq3$, define recursively
\[
 A_i^{(0)}=A_i,\qquad
 A_i^{(k+1)}=G_{N-1}\bigl(A_1^{(k)},\ldots,
 \widehat{A_i^{(k)}},\ldots,A_N^{(k)}\bigr),
\]
where the hat denotes omission of the indicated term.
Then the sequences $\{A_i^{(k)}\}_{k\geq0}$ all converge in operator norm to a common positive-definite Hermitian limit, denoted by $G_N(A_1,\ldots,A_N)$.
This mean is invariant under arbitrary permutations of its inputs, and, for every invertible operator $b$,
\begin{equation}\label{eq:congruence}
 G_N(b^\dagger A_1b,\ldots,b^\dagger A_Nb)
 =b^\dagger G_N(A_1,\ldots,A_N)b.
\end{equation}
For $N=2$, the binary geometric mean $G_2(A_1,A_2)=A_1\#A_2$ also satisfies $G_2(A_1,A_2)=G_2(A_2,A_1)$ and the congruence invariance identity \eqref{eq:congruence}; see \cite[proof of Theorem 3.2]{ALM}.
\end{theorem}
\par\Needspace{3\baselineskip}
Applying Theorem \ref{thm:ALM} on each finite-dimensional homogeneous subspace and taking the direct sum yields the following geometric mean of positive-definite automorphisms of $V$.\par\nopagebreak[2]

\begin{lemma}\label{lem:meanAut}
Let $N\geq1$ be an integer, and let $A_1,\ldots,A_N\in\Aut(V)$ be positive-definite automorphisms.
On each nonzero $V_d$, define
\[
 P_d=G_N(A_1|_{V_d},\ldots,A_N|_{V_d}).
\]
When $V_d=0$, set $P_d=0$.
Then $P=\bigoplus_{d\geq0}P_d$ is a positive-definite automorphism.
Denote this operator by $G_N(A_1,\ldots,A_N)$.
It is also permutation invariant, and \eqref{eq:congruence} holds for every $b\in\Aut(V)$.
\end{lemma}
\begin{proof}
\emph{(1) Positive-definite automorphism.}
We first prove $P\in\Aut(V)$ by induction on $N$.
The assertion holds for $N=1$, and the case $N=2$ is Lemma \ref{lem:positive}.
Suppose that $N\geq3$ and that the assertion holds for $N-1$.
Using the induction hypothesis, define $A_i^{(k)}$ on $V$ by the recursion in Theorem \ref{thm:ALM}.
Then every $A_i^{(k)}$ is a positive-definite automorphism.
For each nonzero $V_d$, write
\[
 A_{i,d}^{(k)}=A_i^{(k)}|_{V_d}.
\]
By the construction of the geometric mean on homogeneous subspaces, $\{A_{i,d}^{(k)}\}_{k\geq0}$ is precisely the iterative sequence in Theorem \ref{thm:ALM} on $V_d$.
Thus
\[
 \|A_{i,d}^{(k)}-P_d\|_{\mathrm{op},d}\longrightarrow0
 ,\qquad k\longrightarrow\infty
\]
for each nonzero $V_d$ and each $i$.

Fix nonzero homogeneous vectors $u\in V_p$ and $v\in V_q$, and $n\in\Z$.
Set $r=p+q-n-1$, so that $u_nv\in V_r$.
If $V_r=0$, both $u_nv$ and $(P_pu)_n(P_qv)$ are zero, and the required compatibility with products is immediate.
Assume henceforth that $V_r\neq0$.
The above operator norm convergence gives, respectively,
\[
 \begin{aligned}
 A_{1,p}^{(k)}u&\longrightarrow P_pu &&\text{in }V_p\text{},\\
 A_{1,q}^{(k)}v&\longrightarrow P_qv &&\text{in }V_q\text{},\\
 A_{1,r}^{(k)}(u_nv)&\longrightarrow P_r(u_nv) &&\text{in }V_r\text{}.
 \end{aligned}
\]
The bilinear map
\[
 \begin{aligned}
 V_p\times V_q&\longrightarrow V_r,\\
 (x,y)&\longmapsto x_ny
 \end{aligned}
\]
is continuous on these finite-dimensional spaces.
Since all norms on a finite-dimensional space induce the same topology, this map is also continuous with respect to the norms induced by $\HH$.
As $A_1^{(k)}\in\Aut(V)$, we have
\[
 A_{1,r}^{(k)}(u_nv)
   =(A_{1,p}^{(k)}u)_n(A_{1,q}^{(k)}v).
\]
Taking limits in $V_r$ gives
\[
 P_r(u_nv)=(P_pu)_n(P_qv).
\]
Since $P|_{V_d}=P_d$, this is exactly
\[
 P(u_nv)=(Pu)_n(Pv).
\]
Every vector is a finite sum of homogeneous vectors, so bilinearity gives this identity for arbitrary $u,v\in V$.
Every $A_1^{(k)}$ fixes $\one,\omega$.
Taking limits in $V_0,V_2$, respectively, gives $P_0\one=\one$ and $P_2\omega=\omega$, so $P$ also fixes these vectors.
By Theorem \ref{thm:ALM}, the operator $P_d$ on each nonzero $V_d$ is positive definite and hence invertible.
The direct sum of these inverses gives the inverse of $P$ on $V$.
Thus $P\in\Aut(V)$.
By Remark \ref{rem:graded-positive}, $P$ is a positive-definite Hermitian operator with respect to $\HH$, and is therefore a positive-definite automorphism.

\smallskip\noindent\emph{(2) Permutation invariance.}
Let $S_N$ denote the symmetric group on the set $\{1,\ldots,N\}$.
Take any permutation $\tau\in S_N$ and write
\[
 \widetilde P=G_N(A_{\tau(1)},\ldots,A_{\tau(N)}).
\]
By (1), $\widetilde P$ is a positive-definite automorphism on $V$.
For each nonzero $V_d$, write $A_{i,d}=A_i|_{V_d}$.
The definition on homogeneous subspaces and permutation invariance of the finite-dimensional geometric mean in Theorem \ref{thm:ALM} give
\[
 \begin{aligned}
 \widetilde P|_{V_d}=G_N(A_{\tau(1),d},\ldots,A_{\tau(N),d})=G_N(A_{1,d},\ldots,A_{N,d})=P_d.
 \end{aligned}
\]
Every $v\in V$ is a finite sum $v=\sum_{d\geq0}v_d$, where $v_d\in V_d$, so
\[
 \widetilde Pv=\sum_{d\geq0}\widetilde P v_d
              =\sum_{d\geq0}P_dv_d=Pv.
\]
Therefore $\widetilde P=P$, that is,
\[
 G_N(A_{\tau(1)},\ldots,A_{\tau(N)})
   =G_N(A_1,\ldots,A_N).
\]

\smallskip\noindent\emph{(3) Congruence invariance.}
Take $b\in\Aut(V)$ and set $B_i=b^\dagger A_i b$.
By \eqref{eq:adjointAut}, $b^\dagger\in\Aut(V)$, so $B_i\in\Aut(V)$.
Moreover, since $A_i^\dagger=A_i$,
\[
 B_i^\dagger=B_i,\qquad
 \HH(B_iv,v)=\HH(A_i bv,bv)>0,\quad 0\neq v\in V,
\]
where positivity uses invertibility of $b$.
Thus all $B_i$ are positive-definite automorphisms, and (1) shows that $Q=G_N(B_1,\ldots,B_N)$ is a positive-definite automorphism on $V$.

Fix a nonzero homogeneous subspace $V_d$, and write $b_d=b|_{V_d}$ and $A_{i,d}=A_i|_{V_d}$.
Since $b,b^{-1}$ both preserve $V_d$, the operator $b_d$ is invertible.
For $u,v\in V_d$, the definition of the adjoint gives
\[
 \HH(b_du,v)=\HH(bu,v)=\HH(u,b^\dagger v).
\]
Since $b^\dagger$ also preserves $V_d$, uniqueness of the finite-dimensional adjoint yields
\[
 b_d^\dagger=b^\dagger|_{V_d},\qquad
 B_i|_{V_d}=b_d^\dagger A_{i,d}b_d.
\]
Applying \eqref{eq:congruence} to the invertible operator $b_d$ on the Hermitian space $V_d$, we obtain
\[
 \begin{aligned}
 Q|_{V_d}
 &=G_N(B_1|_{V_d},\ldots,B_N|_{V_d})\\
 &=G_N(b_d^\dagger A_{1,d}b_d,\ldots,b_d^\dagger A_{N,d}b_d)\\
 &=b_d^\dagger G_N(A_{1,d},\ldots,A_{N,d})b_d\\
 &=b_d^\dagger P_d b_d\\
 &=(b^\dagger P b)|_{V_d}.
 \end{aligned}
\]
Thus $Q$ and $b^\dagger P b$ have the same restriction to every homogeneous subspace.
Since $V=\bigoplus_{d\geq0}V_d$ is a direct sum, linearity gives $Q=b^\dagger P b$, that is,
\[
 G_N(b^\dagger A_1b,\ldots,b^\dagger A_Nb)
   =b^\dagger G_N(A_1,\ldots,A_N)b.
\]
This proves \eqref{eq:congruence} for every $b\in\Aut(V)$.
\end{proof}

\Needspace{3\baselineskip}
\subsection{Construction of a group-invariant unitary structure}
For a finite subgroup of $\Aut(V)$, the geometric mean in Lemma \ref{lem:meanAut} gives the following unitarization. A related result for compact subgroups is proved in \cite[Proposition A.5]{CGGH} under the additional assumption that $\Aut(V)$ is a finite-dimensional Lie group.\par\nopagebreak[2]

\begin{proposition}\label{prop:finiteunit}
Let $(V,\HH,\theta)$ be a unitary vertex operator algebra of CFT type, and let $\Gamma\subseteq\Aut(V)$ be a finite group.
There exists a positive-definite automorphism $s\in\Aut(V)$ such that every element of $s\Gamma s^{-1}$ is unitary with respect to $\HH$.
Moreover, define
\begin{equation}\label{eq:newunitary}
 \HH_{\rm new}(u,v)=\HH(su,sv),\qquad
 \theta_{\rm new}=s^{-1}\theta s.
\end{equation}
Then $(\HH_{\rm new},\theta_{\rm new})$ is a unitary structure on $V$, and, for every $b\in\Gamma$,
\[
 \HH_{\rm new}(bu,bv)=\HH_{\rm new}(u,v),\qquad
 b\theta_{\rm new}=\theta_{\rm new}b.
\]
\end{proposition}
\begin{proof}
Set $N=|\Gamma|$.
For every $a\in\Gamma$, formula \eqref{eq:adjointAut} shows that the operator $Q_a=a^\dagger a$ belongs to $\Aut(V)$ and satisfies
\[
 Q_a^\dagger=Q_a,\qquad
 \HH(Q_a u,u)=\HH(au,au)>0,\quad 0\neq u\in V.
\]
Hence each $Q_a$ is a positive-definite automorphism.
By Lemma \ref{lem:meanAut},
\[
 P=G_N\bigl((Q_a)_{a\in\Gamma}\bigr)
\]
is also a positive-definite automorphism, independently of the ordering of $\Gamma$.
For every $b\in\Gamma$,
\[
 b^\dagger Q_a b=(ab)^\dagger(ab)=Q_{ab}.
\]
Since $a\mapsto ab$ is a permutation of $\Gamma$, congruence invariance and permutation invariance in Lemma \ref{lem:meanAut} give
\[
 b^\dagger P b
 =G_N\bigl((b^\dagger Q_a b)_{a\in\Gamma}\bigr)
 =G_N\bigl((Q_{ab})_{a\in\Gamma}\bigr)=P.
\]
Take $s=P^{\frac{1}{2}}$.
By Lemma \ref{lem:positive}, $s$ is a positive-definite automorphism.
Since $s^\dagger=s$ and $s^2=P$,
\[
 (sbs^{-1})^\dagger(sbs^{-1})
 =s^{-1}b^\dagger Pbs^{-1}
 =s^{-1}Ps^{-1}=\id_V.
\]
This proves that every element of $s\Gamma s^{-1}$ is unitary with respect to $\HH$.

We next show that $(\HH_{\rm new},\theta_{\rm new})$ defined in \eqref{eq:newunitary} is a unitary structure.
Since $s$ is invertible and $s\one=\one$, the form $\HH_{\rm new}$ is a normalized positive-definite Hermitian form.
The operator $\theta_{\rm new}$ is antilinear, satisfies $\theta_{\rm new}^2=\id_V$, fixes $\one,\omega$, and preserves all vertex operator algebra products; these properties follow from the corresponding properties of $\theta$ and from $s\in\Aut(V)$.
Since $s$ fixes $\omega$, it commutes with all $L(n)$. Moreover, the definition of $\theta_{\rm new}$ gives $\theta s=s\theta_{\rm new}$.
Thus, for $u,v,w\in V$,
\begin{align*}
 \HH_{\rm new}(Y(u,z)v,w)
 &=\HH(Y(su,z)sv,sw)\\
 &=\HH\bigl(sv,Y\bigl(e^{zL(1)}(-z^{-2})^{L(0)}\theta su,z^{-1}\bigr)sw\bigr)\\
 &=\HH\bigl(sv,sY\bigl(e^{zL(1)}(-z^{-2})^{L(0)}
                  \theta_{\rm new}u,z^{-1}\bigr)w\bigr)\\
 &=\HH_{\rm new}\bigl(v,Y\bigl(e^{zL(1)}(-z^{-2})^{L(0)}
                  \theta_{\rm new}u,z^{-1}\bigr)w\bigr).
\end{align*}
Hence $(\HH_{\rm new},\theta_{\rm new})$ satisfies Definition \ref{def:unitary}.

Finally, unitarity of $sbs^{-1}$ with respect to $\HH$ gives
\[
 \HH_{\rm new}(bu,bv)
 =\HH\bigl((sbs^{-1})su,(sbs^{-1})sv\bigr)
 =\HH(su,sv)=\HH_{\rm new}(u,v).
\]
Applying Proposition \ref{prop:unitaryprops}~(4) to this new unitary structure yields $b\theta_{\rm new}=\theta_{\rm new}b$.
When $\Gamma=\{\id_V\}$, the above construction gives $P=s=\id_V$, so this case is included as well.
\end{proof}

\section{Proof and extension of the main theorem}\label{sec:main}
In this section, we complete the proof of Theorem \ref{thm:main-intro}.
We first establish the correspondence of twisted modules induced by an antilinear vertex operator algebra automorphism.
Combining it with Proposition \ref{prop:finiteunit} and Theorem \ref{thm:paired}, we then deduce $C_2$-cofiniteness from regularity in a single twisted sector.

\Needspace{3\baselineskip}
\subsection{Antilinear automorphisms and equivalences of twisted module categories}\label{subsec:antilinear-transport}
Following \cite[before Definition 2.17]{Tener}, conjugation changes scalar multiplication while retaining the underlying additive group.\par\nopagebreak[2]

\begin{definition}\label{def:conjugate-space}
Let $M$ be a complex vector space.
The \emph{conjugate space} $\overline M$ consists of symbols $\overline w$ indexed by $w\in M$. For $w,x\in M$ and $\lambda\in\VOAComplex$, addition and scalar multiplication on $\overline M$ are defined by
\[
 \overline w+\overline x=\overline{w+x},\qquad
 \lambda\overline w=\overline{\overline\lambda w}.
\]
Here $\overline\lambda$ denotes the complex conjugate of $\lambda$. With these operations, $\overline M$ is clearly a complex vector space. The canonical map
\[
 \begin{aligned}
 c_M:M&\longrightarrow\overline M,\\
 w&\longmapsto\overline w
 \end{aligned}
\]
is an antilinear bijection; explicitly, for $w,x\in M$ and $\lambda,\mu\in\VOAComplex$,
\[
 c_M(\lambda w+\mu x)
 =\overline\lambda\,c_M(w)+\overline\mu\,c_M(x).
\]
\end{definition}

When $c_M$ acts on formal series below, it acts coefficientwise and leaves the formal variables and their powers unchanged.

\par\Needspace{3\baselineskip}
For untwisted modules, \cite[Definition 2.17]{Tener} defines conjugation using a PCT operator. Here this construction extends to weak twisted modules and an arbitrary antilinear automorphism.\par\nopagebreak[2]

\begin{proposition}\label{lem:transport}
Let $g\in\Aut(V)$ be a finite-order automorphism, let $\theta:V\to V$ be an antilinear vertex operator algebra automorphism preserving $\one,\omega$, and set $h=\theta g^{-1}\theta^{-1}$.
For any weak $g$-twisted $V$-module $(M,Y_M)$, the conjugate space $\overline M$ carries a weak $h$-twisted $V$-module structure with mode action given by
\begin{equation}\label{eq:transport}
 u_r^{\overline M}\overline w
 =\overline{(\theta^{-1}u)_r^Mw},
 \qquad u\in V,\ w\in M.
\end{equation}
This construction gives an equivalence between the categories of weak $g$-twisted and weak $h$-twisted $V$-modules, preserving arbitrary direct sums, irreducibility, and the ordinary condition.
In particular, $V$ is $g$-regular if and only if $V$ is $h$-regular.
If $\theta g=g\theta$, then $h=g^{-1}$.
\end{proposition}
\begin{proof}
\emph{(1) The twist and mode indices.}
Let the order of $g$ be $T$.
Since $\theta$ and $\theta^{-1}$ are both antilinear vertex operator algebra automorphisms, $h=\theta g^{-1}\theta^{-1}$ is a linear vertex operator algebra automorphism.
Moreover, $h^m=\theta g^{-m}\theta^{-1}$ for every positive integer $m$, so $h$ also has order $T$.
For $a\in V_g^{[\alpha]}$, where $\alpha\in\{0,\frac1T,\ldots,\frac{T-1}{T}\}$, we have
\[
 h(\theta a)=\theta(g^{-1}a)
 =\theta(e^{-2\pi i\alpha}a)=e^{2\pi i\alpha}\theta a.
\]
This gives $\theta(V_g^{[\alpha]})\subseteq V_h^{[\alpha]}$.
Conversely, take $u\in V_h^{[\alpha]}$.
By $g\theta^{-1}=\theta^{-1}h^{-1}$ and antilinearity of $\theta^{-1}$,
\[
 \begin{aligned}
 g(\theta^{-1}u)
 =\theta^{-1}(h^{-1}u)
 =\theta^{-1}(e^{-2\pi i\alpha}u)=e^{2\pi i\alpha}\theta^{-1}u.
 \end{aligned}
\]
Hence $\theta^{-1}u\in V_g^{[\alpha]}$, and therefore $u=\theta(\theta^{-1}u)\in\theta(V_g^{[\alpha]})$.
Thus
\[
 \theta(V_g^{[\alpha]})=V_h^{[\alpha]}.
\]
In particular, for $u\in V_h^{[\alpha]}$, the original module action satisfies
\[
 Y_M(\theta^{-1}u,z)
 =\sum_{r\in\alpha+\Z}(\theta^{-1}u)_r^M z^{-r-1}.
\]
By \eqref{eq:transport}, $u_r^{\overline M}=0$ when $r\notin\alpha+\Z$.
Thus the new action has the mode indices required for an $h$-twisted module.

\smallskip\noindent\emph{(2) The weak twisted module axioms.}
Combining the modes in \eqref{eq:transport} into a generating series gives
\[
 Y_{\overline M}(u,z)=c_M Y_M(\theta^{-1}u,z)c_M^{-1}.
\]
Indeed, $c_M^{-1}(\overline w)=w$, so for any $\overline w\in\overline M$,
\begin{align*}
 c_M Y_M(\theta^{-1}u,z)c_M^{-1}(\overline w)
 &=c_M\!\left(\sum_{r\in\frac1T\Z}(\theta^{-1}u)_r^M w\,z^{-r-1}\right)\\
 &=\sum_{r\in\frac1T\Z}\overline{(\theta^{-1}u)_r^M w}\,z^{-r-1}\\
 &=\sum_{r\in\frac1T\Z}u_r^{\overline M}\overline w\,z^{-r-1}\\
 &=Y_{\overline M}(u,z)\overline w.
\end{align*}
Since the maps $c_M,c_M^{-1}$ are antilinear, every $u_r^{\overline M}$ is a complex-linear operator.
Since $\theta^{-1}$ is antilinear, $u\mapsto Y_{\overline M}(u,z)$ is also complex-linear.
The identity $\theta^{-1}\one=\one$ gives $Y_{\overline M}(\one,z)=\id_{\overline M}$.
For fixed $u\in V$ and $w\in M$, lower truncation in the original module gives $(\theta^{-1}u)_r^Mw=0$ for sufficiently large $r\in\frac1T\Z$.
Formula \eqref{eq:transport} therefore ensures that the new action satisfies the same truncation condition.

We now verify the twisted Jacobi identity.
Fix $u\in V_h^{[\alpha]}$ and $v\in V$.
Apply \eqref{eq:twjacobi} on $M$ to $\theta^{-1}u,\theta^{-1}v$, and then apply $A\mapsto c_MAc_M^{-1}$ to each operator coefficient, leaving the formal variables and their powers unchanged.
Since $\alpha\in\frac1T\Z\subseteq\R$, the formal delta functions and fractional binomial expansions have real coefficients, so these scalar coefficients remain unchanged.
The two product terms satisfy, respectively,
\[
 \begin{aligned}
 &c_M Y_M(\theta^{-1}u,z_1)Y_M(\theta^{-1}v,z_2)c_M^{-1} =Y_{\overline M}(u,z_1)Y_{\overline M}(v,z_2),\\
 &c_M Y_M(\theta^{-1}v,z_2)Y_M(\theta^{-1}u,z_1)c_M^{-1} =Y_{\overline M}(v,z_2)Y_{\overline M}(u,z_1).
 \end{aligned}
\]
On the other hand, since $\theta^{-1}$ preserves vertex operator algebra products, coefficientwise we have
\[
 \theta^{-1}(Y(u,z_0)v)
 =Y(\theta^{-1}u,z_0)\theta^{-1}v.
\]
Thus the iterate term becomes
\[
 \begin{aligned}
 c_M Y_M\bigl(Y(\theta^{-1}u,z_0)\theta^{-1}v,z_2\bigr)c_M^{-1}=Y_{\overline M}(Y(u,z_0)v,z_2).
 \end{aligned}
\]
The resulting identity is
\begin{align*}
 &z_0^{-1}\delta\!\left(\frac{z_1-z_2}{z_0}\right)
 Y_{\overline M}(u,z_1)Y_{\overline M}(v,z_2) -z_0^{-1}\delta\!\left(\frac{z_2-z_1}{-z_0}\right)
 Y_{\overline M}(v,z_2)Y_{\overline M}(u,z_1)\\
 &\hspace{12mm}=z_2^{-1}\left(\frac{z_1-z_0}{z_2}\right)^{-\alpha}
 \delta\!\left(\frac{z_1-z_0}{z_2}\right)
 Y_{\overline M}(Y(u,z_0)v,z_2),
\end{align*}
which is the required $h$-twisted Jacobi identity.
Together with the mode indices established in (1), this proves that \eqref{eq:transport} defines a weak $h$-twisted module structure.

\smallskip\noindent\emph{(3) Construction of the functor $F$.}
Using notation similar to that in \cite[Definition 2.7~(1)]{AW}, let $\WMod_g(V)$ and $\WMod_h(V)$ denote, respectively, the categories of all weak $g$-twisted and weak $h$-twisted $V$-modules, with module homomorphisms as morphisms.
For $M\in\WMod_g(V)$, let $F(M)$ be the module constructed in (1)--(2), with underlying vector space $\overline M$ and action
\[
 Y_{F(M)}(u,z)=c_M Y_M(\theta^{-1}u,z)c_M^{-1}.
\]
We use $F(M)$ to denote the module with this action and $\overline M$ to denote its underlying conjugate space.
For a morphism $f:M\to N$ in $\WMod_g(V)$, define
\[
 \begin{aligned}
 F(f):F(M)&\longrightarrow F(N),\\
 \overline w&\longmapsto\overline{f(w)}.
 \end{aligned}
\]
This map preserves addition.
For $\lambda\in\VOAComplex$, scalar multiplication in the conjugate space and complex-linearity of $f$ give
\begin{align*}
 F(f)(\lambda\overline w)
 =F(f)\bigl(\overline{\overline\lambda w}\bigr)
 =\overline{f(\overline\lambda w)}
 =\overline{\overline\lambda f(w)}
 =\lambda\,\overline{f(w)}
 =\lambda\,F(f)(\overline w).
\end{align*}
Thus $F(f)$ is complex-linear.
Moreover, \eqref{eq:transport} and compatibility of $f$ with the original module modes give
\begin{align*}
 F(f)\bigl(u_r^{F(M)}\overline w\bigr)
 =\overline{f\bigl((\theta^{-1}u)_r^M w\bigr)}
 =\overline{(\theta^{-1}u)_r^N f(w)}
 =u_r^{F(N)}\overline{f(w)}
 =u_r^{F(N)}F(f)(\overline w).
\end{align*}
Hence $F(f):F(M)\to F(N)$ is a module homomorphism.
For any $w\in M$,
\[
 F(\id_M)(\overline w)=\overline w,
\]
and, for another morphism $q:N\to P$,
\[
 F(q\circ f)(\overline w)
 =\overline{q(f(w))}
 =F(q)\bigl(F(f)(\overline w)\bigr).
\]
Therefore
\[
 F(\id_M)=\id_{F(M)},\qquad F(q\circ f)=F(q)\circ F(f),
\]
which defines the functor $F:\WMod_g(V)\to\WMod_h(V)$.

\smallskip\noindent\emph{(4) The functor $G$ and natural isomorphisms.}
Since $h=\theta g^{-1}\theta^{-1}$, we have
\[
 \theta^{-1}h^{-1}(\theta^{-1})^{-1}
 =\theta^{-1}(\theta g\theta^{-1})\theta=g.
\]
Replacing $g,h,\theta$ in (1)--(3) by $h,g,\theta^{-1}$, respectively, therefore gives a functor
\[
 G:\WMod_h(V)\longrightarrow\WMod_g(V).
\]
Explicitly, for $N\in\WMod_h(V)$, the underlying vector space of $G(N)$ is $\overline N$, and
\[
 Y_{G(N)}(u,z)=c_NY_N(\theta u,z)c_N^{-1}.
\]
For a morphism $k:N_1\to N_2$ in $\WMod_h(V)$, define
\[
 \begin{aligned}
 G(k):G(N_1)&\longrightarrow G(N_2),\\
 \overline w&\longmapsto\overline{k(w)},\quad w\in N_1.
 \end{aligned}
\]
We now construct the natural isomorphisms
\[
 J:G\circ F\xrightarrow{\ \sim\ }\operatorname{Id}_{\WMod_g(V)},
 \qquad
 K:F\circ G\xrightarrow{\ \sim\ }\operatorname{Id}_{\WMod_h(V)}.
\]

For $M\in\WMod_g(V)$, the underlying vector space of $G(F(M))$ is $\overline{\overline M}$.
Scalar multiplication in the double conjugate space satisfies
\[
 \lambda\,\overline{\overline w}
 =\overline{\overline\lambda\,\overline w}
 =\overline{\overline{\lambda w}}.
\]
Thus the canonical bijection
\[
 \begin{aligned}
 J_M:G(F(M))&\longrightarrow M,\\
 \overline{\overline w}&\longmapsto w
 \end{aligned}
\]
preserves addition and satisfies $J_M(\lambda\,\overline{\overline w})=\lambda w
=\lambda J_M(\overline{\overline w})$, so it is a complex-linear isomorphism.

The mode action after the two successive transports satisfies
\[
 \begin{aligned}
 u_r^{G(F(M))}\overline{\overline w}
 =\overline{(\theta u)_r^{F(M)}\overline w}
 =\overline{\overline{(\theta^{-1}\theta u)_r^M w}}
 =\overline{\overline{u_r^M w}},
 \end{aligned}
\]
and hence
\[
 J_M\!\left(u_r^{G(F(M))}\overline{\overline w}\right)
 =u_r^M w=u_r^M J_M(\overline{\overline w}).
\]
Thus $J_M$ is a $g$-twisted module isomorphism.
For every morphism $f:M\to N$ in $\WMod_g(V)$, we have
\[
 G(F(f))(\overline{\overline w})=\overline{\overline{f(w)}}.
\]
Consequently, for each $w\in M$,
\[
 \begin{aligned}
 (J_N\circ G(F(f)))(\overline{\overline w})
 =J_N(\overline{\overline{f(w)}})=f(w)
 =(f\circ J_M)(\overline{\overline w}),
 \end{aligned}
\]
so $J_N\circ G(F(f))=f\circ J_M$.
Thus the family $(J_M)_{M\in\WMod_g(V)}$ satisfies the naturality condition and gives a natural isomorphism $J:G\circ F\xrightarrow{\sim}\operatorname{Id}_{\WMod_g(V)}$.

On the other hand, for $N\in\WMod_h(V)$, define
\[
 \begin{aligned}
 K_N:F(G(N))&\longrightarrow N,\\
 \overline{\overline w}&\longmapsto w.
 \end{aligned}
\]
Complex-linearity and bijectivity follow as above.
The mode action after the two successive transports satisfies
\[
 \begin{aligned}
 u_r^{F(G(N))}\overline{\overline w}
 =\overline{(\theta^{-1}u)_r^{G(N)}\overline w}
 =\overline{\overline{(\theta\theta^{-1}u)_r^Nw}}
 =\overline{\overline{u_r^Nw}}.
 \end{aligned}
\]
Thus $K_N$ is an $h$-twisted module isomorphism.
For every morphism $k:N_1\to N_2$ in $\WMod_h(V)$ and every $w\in N_1$,
\[
 \begin{aligned}
 (K_{N_2}\circ F(G(k)))(\overline{\overline w})
 =K_{N_2}(\overline{\overline{k(w)}})=k(w)
 =(k\circ K_{N_1})(\overline{\overline w}).
 \end{aligned}
\]
Therefore $(K_N)_{N\in\WMod_h(V)}$ gives a natural isomorphism $K:F\circ G\xrightarrow{\sim}\operatorname{Id}_{\WMod_h(V)}$.
Thus $F,G$ are quasi-inverse functors, and the categories $\WMod_g(V)$ and $\WMod_h(V)$ are equivalent.

\smallskip\noindent\emph{(5) Submodules and irreducibility.}
Let $M\in\WMod_g(V)$, and let $U\subseteq M$ be a complex-linear subspace.
Since $c_M$ is antilinear, $c_M(U)$ is still a complex-linear subspace of $\overline M$: closure under addition follows from the definition, and, for $w\in U$ and $\lambda\in\VOAComplex$,
\[
 \lambda\overline w=\overline{\overline\lambda w}\in c_M(U).
\]
If $U$ is a submodule of $M$, then, for any $u\in V$ and $w\in U$,
\[
 u_r^{F(M)}\overline w
 =\overline{(\theta^{-1}u)_r^M w}\in c_M(U),
\]
because $\theta^{-1}u\in V$ and $U$ is stable under all modes of the original module.
Hence $c_M(U)$ is a submodule of $F(M)$.

Conversely, suppose that $c_M(U)$ is a submodule of $F(M)$.
For any $a\in V$, $w\in U$, and mode index $r$, take $u=\theta a$ in \eqref{eq:transport} to obtain
\[
 c_M(a_r^M w)
 =\overline{a_r^M w}
 =(\theta a)_r^{F(M)}\overline w\in c_M(U).
\]
Injectivity of $c_M$ gives $a_r^M w\in U$, so $U$ is a submodule.

Every complex-linear subspace of $F(M)=\overline M$ can be written uniquely as $c_M(U)$, where $U$ is its inverse image under $c_M$.
The preceding argument therefore gives a bijection between all submodules on the two sides.
Since $c_M$ is bijective,
\[
 0\subsetneq U\subsetneq M
 \quad\Longleftrightarrow\quad
 0\subsetneq c_M(U)\subsetneq F(M).
\]
Thus $M$ is irreducible if and only if $F(M)$ is irreducible.

\smallskip\noindent\emph{(6) Direct sums.}
Let $\{M_j\}_{j\in I}$ be any family of modules in $\WMod_g(V)$, and set $M=\bigoplus_{j\in I}M_j$.
Define
\[
 \begin{aligned}
 \Phi:F(M)&\longrightarrow\bigoplus_{j\in I}F(M_j),\\
 \overline{(w_j)_{j\in I}}&\longmapsto(\overline{w_j})_{j\in I}.
 \end{aligned}
\]
Every vector in a direct sum has only finitely many nonzero components, and the indices of the nonzero components are unchanged by the transport.
Thus $\Phi$ is well-defined and bijective.
It preserves addition and satisfies
\[
 \begin{aligned}
 \Phi\bigl(\lambda\,\overline{(w_j)_{j\in I}}\bigr)
 &=\Phi\bigl(\overline{(\overline\lambda w_j)_{j\in I}}\bigr)
 =(\overline{\overline\lambda w_j})_{j\in I}\\
 &=(\lambda\overline{w_j})_{j\in I}
 =\lambda\,\Phi\bigl(\overline{(w_j)_{j\in I}}\bigr),
 \end{aligned}
\]
so $\Phi$ is complex-linear.
The modes on the original direct sum act componentwise, which, together with \eqref{eq:transport}, gives
\begin{align*}
 \Phi\!\left(u_r^{F(M)}\overline{(w_j)_{j\in I}}\right)
 &=\Phi\!\left(\overline{\bigl((\theta^{-1}u)_r^{M_j}w_j\bigr)_{j\in I}}\right)\\
 &=\bigl(\overline{(\theta^{-1}u)_r^{M_j}w_j}\bigr)_{j\in I}\\
 &=\bigl(u_r^{F(M_j)}\overline{w_j}\bigr)_{j\in I}\\
 &=u_r^{\oplus_{j\in I}F(M_j)}\Phi\bigl(\overline{(w_j)_{j\in I}}\bigr).
\end{align*}
Therefore $\Phi$ gives an $h$-twisted module isomorphism
\[
 F\!\left(\bigoplus_{j\in I}M_j\right)\simeq\bigoplus_{j\in I}F(M_j).
\]

\smallskip\noindent\emph{(7) The ordinary condition.}
For $M\in\WMod_g(V)$, the convention for Virasoro modes,
\[
 Y_M(\omega,z)=\sum_{n\in\Z}L_M(n)z^{-n-2}
\]
gives $\omega_1^M=L_M(0)$.
Taking $u=\omega$ and $r=1$ in \eqref{eq:transport} and using $\theta^{-1}\omega=\omega$, we obtain
\[
 \begin{aligned}
 L_{F(M)}(0)\overline w
 =\omega_1^{F(M)}\overline w
 =\overline{(\theta^{-1}\omega)_1^M w}
 =\overline{\omega_1^M w}
 =\overline{L_M(0)w}.
 \end{aligned}
\]
For each $\lambda\in\VOAComplex$, let $M_\lambda=\{w\in M:L_M(0)w=\lambda w\}$ be the $L_M(0)$-eigenspace with eigenvalue $\lambda$, and write $F(M_\lambda):=c_M(M_\lambda)\subseteq F(M)$ for the corresponding conjugate vector subspace.
If $w\in M_\lambda$, that is, $L_M(0)w=\lambda w$, then
\[
 L_{F(M)}(0)\overline w
 =\overline{\lambda w}=\overline\lambda\,\overline w,
\]
so $F(M_\lambda)\subseteq F(M)_{\overline\lambda}$.
Conversely, if $\overline w\in F(M)_{\overline\lambda}$, then
\[
 \overline{L_M(0)w}
 =\overline\lambda\,\overline w=\overline{\lambda w}.
\]
Injectivity of $c_M$ gives $L_M(0)w=\lambda w$, that is, $w\in M_\lambda$.
Therefore
\[
 F(M)_{\overline\lambda}=F(M_\lambda).
\]
If $M$ is ordinary, its weight-space decomposition and the preceding identity yield the canonical vector-space identification
\[
 F(M)=F(\bigoplus_{\lambda\in\VOAComplex}M_\lambda)
     \simeq\bigoplus_{\lambda\in\VOAComplex}F(M_\lambda)
     =\bigoplus_{\lambda\in\VOAComplex}F(M)_{\overline\lambda},
\]
so $L_{F(M)}(0)$ acts semisimply.
Every complex basis of $M_\lambda$ is mapped by $c_M$ to a complex basis of $F(M_\lambda)$, and hence
\[
 \dim F(M)_{\overline\lambda}
 =\dim F(M_\lambda)=\dim M_\lambda<\infty.
\]
To verify the lower truncation condition on weights, replace $\lambda$ in the eigenspace identity by $\lambda+s$ to obtain
\[
 F(M)_{\overline{\lambda+s}}=F(M_{\lambda+s}).
\]
When $s\in\frac1T\Z$, the number $s$ is real, so $\overline{\lambda+s}=\overline\lambda+s$, and therefore
\[
 F(M)_{\overline\lambda+s}=F(M_{\lambda+s}).
\]
For each fixed $\lambda$, the ordinary condition in Definition \ref{def:graded-twisted} ensures that $M_{\lambda+s}=0$ for sufficiently negative $s\in\frac1T\Z$.
Thus $F(M)_{\overline\lambda+s}=0$ for the same values of $s$.
Since $\lambda\mapsto\overline\lambda$ is a bijection of $\VOAComplex$, the weights of $F(M)$ satisfy the lower truncation condition in every $\frac1T\Z$-coset.
Therefore $F(M)$ is ordinary.

Replacing $g,h,\theta$ in the preceding argument by $h,g,\theta^{-1}$, respectively, shows that $G$ also maps ordinary modules to ordinary modules.
Thus, if $F(M)$ is ordinary, so is $G(F(M))$.
By (4), $J_M:G(F(M))\to M$ is a module isomorphism and
\[
 J_M L_{G(F(M))}(0)=L_M(0)J_M.
\]
Hence $J_M$ preserves semisimplicity of $L(0)$, the dimensions of the weight spaces, and the lower truncation condition on weights, so $M$ is ordinary.
We have therefore proved
\[
 M\text{ ordinary}\quad\Longleftrightarrow\quad F(M)\text{ ordinary}.
\]
\smallskip\noindent\emph{(8) Equivalence of regularity.}
Suppose that $V$ is $g$-regular, and let $N$ be any weak $h$-twisted module.
Take $M=G(N)$.
Then $M\in\WMod_g(V)$, and the isomorphism $K_N:F(G(N))\to N$ from (4) gives $N\simeq F(M)$.
By $g$-regularity, we may write
\[
 M\simeq\bigoplus_{j\in I}M_j,
\]
where each $M_j$ is an irreducible ordinary $g$-twisted module.
By (5)--(7),
\[
 N\simeq F(M)\simeq\bigoplus_{j\in I}F(M_j),
\]
and each $F(M_j)$ is an irreducible ordinary $h$-twisted module.
Hence $V$ is $h$-regular.
Reversing the roles of $g,h$ and, correspondingly, of $F,G$ gives the converse in the same way.
Thus $g$-regularity and $h$-regularity are equivalent.
Finally, if $\theta g=g\theta$, then $h=\theta g^{-1}\theta^{-1}=g^{-1}$, proving the last assertion.
\end{proof}

\Needspace{3\baselineskip}
\subsection{Proof of the main theorem}
With these preparations in place, we now prove Theorem \ref{thm:main-intro}.
\begin{proof}[Proof of Theorem \ref{thm:main-intro}]
Let $V$ be a unitary vertex operator algebra of CFT type, and let $g\in\Aut(V)$ be a finite-order automorphism.
If $V$ is $g$-rational and $C_2$-cofinite, then $V$ is $g$-regular by \cite[Theorem 3.7]{Yamauchi}, as recalled in \eqref{eq:known}.

Conversely, suppose that $V$ is $g$-regular.
Applying Proposition \ref{prop:finiteunit} to the finite cyclic group $\Gamma=\langle g\rangle$ gives a unitary structure $(\HH_{\rm new},\theta_{\rm new})$ satisfying
\[
 \HH_{\rm new}(gu,gv)=\HH_{\rm new}(u,v),\qquad
 g\theta_{\rm new}=\theta_{\rm new}g.
\]
This construction leaves the vertex operator algebra structure $(Y,\one,\omega)$ and the automorphism $g$ unchanged, so the original $g$-regularity remains valid.
Applying Proposition \ref{lem:transport} to $\theta_{\rm new}$ shows that $V$ is also $g^{-1}$-regular.
On the other hand, Proposition \ref{prop:unitaryprops}~(3) gives self-contragredience of $V$.
Thus $V$ satisfies all the hypotheses of Theorem \ref{thm:paired}, which implies that $V$ is $C_2$-cofinite.
Finally, by Remark \ref{rem:module-relations}~(2), $g$-regularity implies $g$-rationality.
This proves the desired equivalence.
\end{proof}

\Needspace{3\baselineskip}
\subsection{An extended criterion in the self-contragredient case}
In the preceding proof, the unitary hypothesis is used to ensure self-contragredience and to construct an antilinear vertex operator algebra automorphism commuting with $g$.
When these two conditions hold directly, we therefore obtain the following result.\par\nopagebreak[2]

\begin{corollary}\label{cor:real}
Let $V$ be a self-contragredient vertex operator algebra of CFT type, and let $g\in\Aut(V)$ have finite order.
If there exists an antilinear vertex operator algebra automorphism $\theta$ preserving $\one,\omega$ and commuting with $g$, then
\[
 V\text{ is }g\text{-regular}
 \quad\Longleftrightarrow\quad
 V\text{ is }g\text{-rational and }C_2\text{-cofinite}.
\]
\end{corollary}
\begin{proof}
If $V$ is $g$-regular, Proposition \ref{lem:transport} gives $g^{-1}$-regularity, and Theorem \ref{thm:paired} then gives $C_2$-cofiniteness; $g$-rationality follows from $g$-regularity.
The converse follows directly from \cite[Theorem 3.7]{Yamauchi}.
\end{proof}

\section{Application: twisted regularity of a tensor product of Ising vertex operator algebras}\label{sec:example}
We use the triple tensor product of the Ising vertex operator algebra and a cyclic permutation of order three to illustrate the implication from $g$-regularity to $C_2$-cofiniteness in Theorem \ref{thm:main-intro}.
We first use regularity of the Ising vertex operator algebra and the categorical correspondence for permutation-twisted modules to verify complete reducibility of all weak $g$-twisted modules, and then apply the main theorem to obtain $C_2$-cofiniteness.

\Needspace{3\baselineskip}
\subsection{The universal Virasoro vertex operator algebra and the Ising vertex operator algebra}
For the universal Virasoro vertex operator algebra and its simple quotient, see \cite[Section 4]{FZ}, \cite[Section 6]{LL}, \cite[Section 4.1]{DLunit}, and \cite[Section 2.2.3]{AM}. The notation introduced below will also be used in Section \ref{sec:counter}.\par\nopagebreak[2]

\begin{definition}\label{def:ising}
Let $\Vir$ be the Virasoro algebra, with generators $L(n)$ for $n\in\Z$ and a central element $C$, subject to the relations
\[
 [L(m),L(n)]=(m-n)L(m+n)
   +\frac{m^3-m}{12}\delta_{m+n,0}C.
\]
For $c\in\VOAComplex$, set $\mathfrak b=\VOAComplex C\oplus\Span_\VOAComplex\{L(n):n\geq-1\}$, and let $\VOAComplex_c=\VOAComplex\one$ be the one-dimensional $\mathfrak b$-module satisfying $C\one=c\one$ and $L(n)\one=0$ for $n\geq-1$.
Writing $\mathcal U$ for the universal enveloping algebra, define
\[
 \Vir^c=\mathcal U(\Vir)\otimes_{\mathcal U(\mathfrak b)}\VOAComplex_c.
\]
This vacuum module carries a unique vertex operator algebra structure such that
\[
 \omega=L(-2)\one,\qquad
 Y(\omega,z)=\sum_{n\in\Z}L(n)z^{-n-2}.
\]
The resulting vertex operator algebra is called the \emph{universal Virasoro vertex operator algebra} of central charge $c$.

Denote the unique simple quotient of $\Vir^c$ by $L(c,0)$.
The \emph{Ising vertex operator algebra} is the simple Virasoro vertex operator algebra of central charge $\frac{1}{2}$, namely
\[
 U=L\!\left(\tfrac12,0\right).
\]
Its vacuum and conformal vector are denoted by $\one_U,\omega_U$, respectively.
\end{definition}
The universal Virasoro vertex operator algebra $\Vir^c$ has PBW basis
\[
 L(-n_1)\cdots L(-n_k)\one,
 \qquad n_1\geq\cdots\geq n_k\geq2,\quad k\geq0,
\]
with corresponding weight $n_1+\cdots+n_k$.
Consequently, $\Vir^c$ is of CFT type, all its weight spaces are finite-dimensional, and $(\Vir^c)_1=0$ and $(\Vir^c)_2=\VOAComplex\omega$, where $\omega\neq0$.

\par\Needspace{3\baselineskip}
The Ising vertex operator algebra corresponds to the minimal-series central charge
\[
 c_{p,q}=1-\frac{6(p-q)^2}{pq},\qquad (p,q)=(3,4).
\]
As a simple quotient of $\Vir^{\frac{1}{2}}$, $U$ is of CFT type. Its unitarity and regularity follow from \cite[Theorem 4.2]{DLunit} and \cite[Theorem 3.13]{DLMreg}, respectively, giving the following proposition.\par\nopagebreak[2]

\begin{proposition}\label{prop:ising-inputs}
$U$ is a regular unitary vertex operator algebra of CFT type, with unitary structure $(\HH_U,\theta_U)$.
\end{proposition}

\Needspace{3\baselineskip}
\subsection{The triple tensor product and a cyclic permutation of order three}
Taking three copies of the Ising vertex operator algebra gives the following instance of the tensor-product and permutation constructions in \cite[Sections 1--3]{BDM}.\par\nopagebreak[2]

\begin{definition}\label{def:ising-permutation}
Let $V=U^{\otimes3}$, equipped with the tensor-product vertex operator algebra structure:
\[
 \begin{aligned}
 Y_V(u_1\otimes u_2\otimes u_3,z)
 &=Y_U(u_1,z)\otimes Y_U(u_2,z)\otimes Y_U(u_3,z),\\
 \one_V&=\one_U\otimes\one_U\otimes\one_U,\\
 \omega_V&=\omega_U\otimes\one_U\otimes\one_U
 +\one_U\otimes\omega_U\otimes\one_U
 +\one_U\otimes\one_U\otimes\omega_U.
 \end{aligned}
\]
Define the cyclic permutation
\[
 \begin{aligned}
 g:V&\longrightarrow V,\\
 u_1\otimes u_2\otimes u_3&\longmapsto u_3\otimes u_1\otimes u_2.
 \end{aligned}
\]
\end{definition}

\par\Needspace{3\baselineskip}
Tensor products preserve unitarity by \cite[Proposition 2.9]{DLunit}. Applied to the preceding construction, this gives the following structural properties.\par\nopagebreak[2]

\begin{proposition}\label{prop:ising-unitary-tensor}
$V$ is a unitary vertex operator algebra of CFT type, and $g\in\Aut(V)$ has order $3$.
\end{proposition}
\begin{proof}
By Proposition \ref{prop:ising-inputs}, $U=\bigoplus_{n\geq0}U_n$ and $U_0=\VOAComplex\one_U$.
Thus
\[
 V_n=\bigoplus_{n_1+n_2+n_3=n}
 U_{n_1}\otimes U_{n_2}\otimes U_{n_3},\qquad
 V_0=\VOAComplex\one_V,
\]
where the sum ranges over nonnegative integers $n_1,n_2,n_3$.
This gives the CFT type grading of $V$.
On pure tensors, define
\[
 \begin{aligned}
 \HH_V(u_1\otimes u_2\otimes u_3,v_1\otimes v_2\otimes v_3)
 &=\prod_{i=1}^3\HH_U(u_i,v_i),\\
 \theta_V(u_1\otimes u_2\otimes u_3)
 &=\theta_Uu_1\otimes\theta_Uu_2\otimes\theta_Uu_3,
 \end{aligned}
\]
and extend sesquilinearly and antilinearly, respectively.
By \cite[Proposition 2.9]{DLunit}, $(\HH_V,\theta_V)$ is a unitary structure on $V$.

By the definition of the tensor-product vertex operator, $g$ preserves all vertex operator algebra products and fixes $\one_V,\omega_V$, so $g\in\Aut(V)$.
Clearly, $g^3=\id_V$.
Moreover, since
\[
 g(\omega_U\otimes\one_U\otimes\one_U)
 =\one_U\otimes\omega_U\otimes\one_U
 \neq\omega_U\otimes\one_U\otimes\one_U,
\]
we have $g\neq\id_V$, so $g$ has order exactly $3$.
\end{proof}

\Needspace{3\baselineskip}
\subsection[Permutation-twisted modules, regularity, and \texorpdfstring{$C_2$}{C2}-cofiniteness]{\texorpdfstring{Permutation-twisted modules, regularity, and $C_2$-cofiniteness}{Permutation-twisted modules, regularity, and C2-cofiniteness}}
To establish $g$-regularity of $V$, we use the correspondence between weak modules for $U$ and weak $g$-twisted modules for $V$. As in Section \ref{subsec:antilinear-transport}, we use notation similar to that in \cite[Definition 2.7~(1)]{AW}: $\WMod(U)$ and $\WMod_g(V)$ denote the categories of all weak $U$-modules and all weak $g$-twisted $V$-modules, respectively, with module homomorphisms as morphisms.
\par\Needspace{3\baselineskip}
For a three-cycle, \cite[Theorem 3.9, Corollary 3.10, and Theorem 4.4]{BDM} give the following isomorphism of categories. Since the twist convention in \cite[(3.1)]{BDM} is inverse to ours, the functors for $g$ are obtained by applying \cite[Corollary 5.1]{BDM} to the inverse cycle.\par\nopagebreak[2]

\begin{theorem}\label{thm:ising-BDM}
The categories $\WMod(U)$ and $\WMod_g(V)$ are isomorphic; that is, there exist mutually inverse functors
\[
 T_g:\WMod(U)\longrightarrow\WMod_g(V),\qquad
 S_g:\WMod_g(V)\longrightarrow\WMod(U),
\]
satisfying
\[
 S_g\circ T_g=\operatorname{Id}_{\WMod(U)},\qquad
 T_g\circ S_g=\operatorname{Id}_{\WMod_g(V)}.
\]
They preserve irreducibility and the ordinary condition.
In particular, $M$ is an irreducible ordinary $U$-module if and only if $T_g(M)$ is an irreducible ordinary $g$-twisted $V$-module.
\end{theorem}

These functors preserve the underlying vector spaces of objects and the underlying linear maps of morphisms.
Moreover, $T_g$ is compatible with arbitrary direct sums:
\begin{equation}\label{eq:ising-direct-sum}
 T_g\!\left(\bigoplus_{i\in I}M_i\right)
 \simeq\bigoplus_{i\in I}T_g(M_i),
\end{equation}
where $\simeq$ denotes an isomorphism of $g$-twisted $V$-modules.
Indeed, direct sums are coproducts in the above weak module categories, and equivalences of categories preserve coproducts.

\par\Needspace{3\baselineskip}
Since this correspondence preserves irreducibility, the ordinary condition, and direct sums, regularity of $U$ yields $g$-regularity of $V$, as follows.\par\nopagebreak[2]

\begin{proposition}\label{prop:ising-g-regular}
The vertex operator algebra $V$ in Definition \ref{def:ising-permutation} is $g$-regular.
\end{proposition}
\begin{proof}
Let $W$ be an arbitrary weak $g$-twisted $V$-module, and set $M=S_g(W)$.
By Theorem \ref{thm:ising-BDM}, $M$ is a weak $U$-module and $W=T_g(M)$.
By Proposition \ref{prop:ising-inputs}, $U$ is regular, so there is a decomposition
\[
 M\simeq\bigoplus_{i\in I}M_i,
\]
where every $M_i$ is an irreducible ordinary $U$-module.
Applying $T_g$ and using \eqref{eq:ising-direct-sum}, we obtain
\[
 W=T_g(M)
 \simeq T_g\!\left(\bigoplus_{i\in I}M_i\right)
 \simeq\bigoplus_{i\in I}T_g(M_i).
\]
By Theorem \ref{thm:ising-BDM}, each $T_g(M_i)$ is an irreducible ordinary $g$-twisted $V$-module.
Since $W$ was arbitrary, $V$ is $g$-regular.
\end{proof}

\par\Needspace{3\baselineskip}
Applying Theorem \ref{thm:main-intro} to Proposition \ref{prop:ising-g-regular} now gives $C_2$-cofiniteness.\par\nopagebreak[2]

\begin{corollary}\label{cor:ising-C2}
$V=L(\tfrac12,0)^{\otimes3}$ is $C_2$-cofinite.
\end{corollary}
\begin{proof}
By Proposition \ref{prop:ising-unitary-tensor}, $V$ is a unitary vertex operator algebra of CFT type and $g$ is a finite-order automorphism.
By Proposition \ref{prop:ising-g-regular}, $V$ is $g$-regular.
Thus Theorem \ref{thm:main-intro} implies that $V$ is $C_2$-cofinite.
\end{proof}

\begin{remark}
The argument in this example proceeds as follows:
\[
 U\text{ regular}
 \xRightarrow{\text{\cite{BDM}}}
 V\text{ is }g\text{-regular}
 \xRightarrow{\text{Theorem }\ref{thm:main-intro}}
 V\text{ is }C_2\text{-cofinite}.
\]
The verification of $g$-regularity uses only the above correspondence of weak module categories and regularity of $U$.
Thus the example illustrates the implication from $g$-regularity to $C_2$-cofiniteness for an automorphism of order three. Alternatively, \cite[Proposition 3.3]{DLMreg} gives regularity of the tensor product $V$ from regularity of $U$, and \cite[Theorem 4.5]{ABD} then gives $C_2$-cofiniteness.
\end{remark}

\section[A counterexample for nonsimple vertex operator algebras of CFT type]{\texorpdfstring{A counterexample for nonsimple vertex operator algebras of CFT type}{A counterexample for nonsimple vertex operator algebras of CFT type}}\label{sec:counter}
We now examine the regularity criterion beyond the unitary case. A fiber product built from the universal Virasoro vertex operator algebra of central charge zero and its trivial quotient gives a nonsimple vertex operator algebra $V$ of CFT type with an automorphism $g$ of order two. Using a zero-product lemma, we show that every weak $g$-twisted module is a direct sum of one-dimensional ordinary modules, so that $V$ is $g$-regular. A surjective homomorphism from $V$ onto the universal Virasoro vertex operator algebra then shows that $V$ is not $C_2$-cofinite. This counterexample rules out an extension under the CFT type hypothesis alone and leads to the question, discussed at the end of the section, of whether simplicity suffices.

\Needspace{3\baselineskip}
\subsection{A fiber product of universal Virasoro vertex operator algebras}
In this section, let $U=\Vir^0$ be the universal Virasoro vertex operator algebra of central charge zero from Definition \ref{def:ising}.
The trivial vertex operator algebra $\VOAComplex$ has vacuum $1$, conformal vector $0$, and vertex operator $Y_{\VOAComplex}(\lambda,z)\mu=\lambda\mu$.
The universal property of the universal Virasoro vertex operator algebra gives a surjective homomorphism of vertex operator algebras
\[
 \begin{gathered}
 \eps:U\longrightarrow\VOAComplex,\\
 \begin{aligned}
 \eps(\one)&=1,\\
 \eps(\omega)&=0.
 \end{aligned}
 \end{gathered}
\]
It preserves conformal weights, so
\[
 I:=\ker\eps=\bigoplus_{d>0}U_d
\]
is a nonzero proper ideal of $U$.

\par\Needspace{3\baselineskip}
The fiber product of the two maps $\eps:U\to\VOAComplex$ is defined below, in analogy with the ring construction in \cite[Notation 1.6]{Moore}.\par\nopagebreak[2]

\begin{definition}\label{def:fiber-counter}
Set
\begin{equation}\label{eq:fiberpaper}
 V=U\times_{\VOAComplex}U
   :=\{(u,v)\in U\oplus U:\eps(u)=\eps(v)\}.
\end{equation}
Equip $V$ with coordinatewise vertex operators and specify the vacuum and conformal vector by
\[
 \begin{aligned}
 Y_V((u_1,u_2),z)(v_1,v_2)
   &=\bigl(Y_U(u_1,z)v_1,Y_U(u_2,z)v_2\bigr),\\
 \one_V&=(\one,\one),\\
 \omega_V&=(\omega,\omega).
 \end{aligned}
\]
Also define
\[
 g(u,v)=(v,u),\qquad
 \bar\eps(u,v)=\eps(u)=\eps(v).
\]
\end{definition}
These data give the desired vertex operator algebra and its automorphism of order two; the verification and the properties of the counterexample are established together in Proposition \ref{thm:counter-paper}.

\Needspace{3\baselineskip}
\subsection{A zero-product lemma for weak twisted modules}
To determine the action on weak twisted modules, we first record a consequence of vanishing vertex operator products.\par\nopagebreak[2]
\begin{lemma}\label{lem:zero-paper}
Let $g$ be an automorphism of order $T$ of a vertex operator algebra $V$, and let $u,v\in V$.
If $Y(u,z)v=0$, then every weak $g$-twisted module $W$ satisfies
\[
 Y_W((g^su)_nv,z)=0,\qquad s,n\in\Z.
\]
\end{lemma}
\begin{proof}
Fix $w\in W$.
By weak commutativity, we may choose $N\in\N$ such that
\[
 \begin{aligned}
 F_w&=(z_1-z_2)^NY_W(u,z_1)Y_W(v,z_2)w\\
    &=(z_1-z_2)^NY_W(v,z_2)Y_W(u,z_1)w.
 \end{aligned}
\]
Lower truncation applied to the first expression gives a uniform lower bound on the powers of $z_2^{\frac{1}{T}}$, while the second expression gives a uniform lower bound on the powers of $z_1^{\frac{1}{T}}$.
Thus
\[
 F_w\in\mathcal L_T(W)
 :=W[[z_1^{\frac{1}{T}},z_2^{\frac{1}{T}}]][z_1^{-\frac{1}{T}},z_2^{-\frac{1}{T}}],
\]
where $\mathcal L_T(W)$ denotes the space of formal series in which the powers of each of the two variables have a uniform lower bound.
Set $\eta=e^{\frac{2\pi i}{T}}$.
By modified weak associativity \cite[Theorems 3.7 and 3.9, (3.51)]{Doyon}, increasing $N$ if necessary gives
\begin{equation}\label{eq:mwa-paper}
 \left.F_w\right|_{z_1^{\frac{1}{T}}=\eta^s(z_2+z_0)^{\frac{1}{T}}}
 =z_0^NY_W(Y(g^{-s}u,z_0)v,z_2)w
 ,\qquad s\in\Z.
\end{equation}
All substitutions are expanded in nonnegative powers of $z_0$.
These results require only lower truncation and the twisted Jacobi identity, and hence apply to arbitrary weak twisted modules here.

By \cite[Remark 2.8, before (2.22)]{LTW}, the following substitution map is injective:
\[
 \begin{aligned}
 \mathcal L_T(W)&\longrightarrow W((z_2^{\frac{1}{T}}))[[z_0]],\\
 F&\longmapsto\left.F\right|_{z_1^{\frac{1}{T}}=(z_2+z_0)^{\frac{1}{T}}}.
 \end{aligned}
\]

Taking $s=0$ in \eqref{eq:mwa-paper}, the hypothesis $Y(u,z)v=0$ and the above injectivity give $F_w=0$.
The same identity then gives, for all $s$,
\[
 0=z_0^NY_W(Y(g^{-s}u,z_0)v,z_2)w
   =\sum_{n\in\Z}Y_W((g^{-s}u)_nv,z_2)w\,z_0^{N-n-1}.
\]
Comparing coefficients of $z_0$, using the arbitrariness of $w$, and replacing $s$ by $-s$ proves the assertion.
\end{proof}

\Needspace{3\baselineskip}
\subsection[\texorpdfstring{$g$-regularity without $C_2$-cofiniteness}{g-regularity without C2-cofiniteness}]{\texorpdfstring{$g$-regularity without $C_2$-cofiniteness}{g-regularity without C2-cofiniteness}}
Applying Lemma \ref{lem:zero-paper} to the fiber product gives the desired counterexample.\par\nopagebreak[2]

\begin{proposition}\label{thm:counter-paper}
The space $V$ in Definition \ref{def:fiber-counter} is a nonsimple vertex operator algebra of CFT type, and $g$ is an automorphism of $V$ of order exactly $2$.
For every weak $g$-twisted $V$-module $W$, the vertex operator map is given by
\begin{equation}\label{eq:scalar-counter}
 Y_W(v,z)=\bar\eps(v)\id_W,\qquad v\in V.
\end{equation}
In particular, $V$ is $g$-regular but not $C_2$-cofinite.
\end{proposition}
\begin{proof}
\smallskip\noindent\emph{(1) The structure of $V$ and the order of $g$.}
Take $u=(u_1,u_2),v=(v_1,v_2)\in V$.
Since $\eps$ is a homomorphism of vertex operator algebras, for every $n\in\Z$ we have
\[
 \eps((u_1)_nv_1)
 =\eps(u_1)_n\eps(v_1)
 =\eps(u_2)_n\eps(v_2)
 =\eps((u_2)_nv_2).
\]
Hence $u_nv\in V$, so the coordinatewise vertex operators are closed on $V$.
Since $\one_V,\omega_V\in V$, the vacuum axiom, creation property, Jacobi identity, and $L(-1)$-derivative property follow coordinatewise from the corresponding identities in $U$.
Moreover, since $\omega_V=(\omega,\omega)$, for $v=(v_1,v_2)\in V$ we have
\[
 \begin{aligned}
 Y_V(\omega_V,z)v
 &=\bigl(Y_U(\omega,z)v_1,Y_U(\omega,z)v_2\bigr)\\
 &=\sum_{n\in\Z}\bigl(L_U(n)v_1,L_U(n)v_2\bigr)z^{-n-2}.
 \end{aligned}
\]
Comparing coefficients with $Y_V(\omega_V,z)=\sum_{n\in\Z}L_V(n)z^{-n-2}$ gives
\[
 L_V(n)(v_1,v_2)=\bigl(L_U(n)v_1,L_U(n)v_2\bigr).
\]
Since $U=\Vir^0$ has central charge zero, $L_U(n)$ satisfies $[L_U(m),L_U(n)]=(m-n)L_U(m+n)$.
Thus
\[
 \begin{aligned}
 [L_V(m),L_V(n)]v
 &=\bigl([L_U(m),L_U(n)]v_1,[L_U(m),L_U(n)]v_2\bigr)\\
 &=(m-n)L_V(m+n)v,
 \end{aligned}
\]
and $V$ also has central charge zero.

We next determine the conformal grading of $V$.
By $U=\VOAComplex\one\oplus I$, for every $v=(v_1,v_2)\in V$ the two coordinates have unique decompositions
\[
 v_j=\lambda_j\one+i_j,\qquad
 \lambda_j=\eps(v_j),\quad i_j\in I,\quad j=1,2.
\]
The condition $\eps(v_1)=\eps(v_2)$ in \eqref{eq:fiberpaper} gives $\lambda_1=\lambda_2=\bar\eps(v)$, and hence
\[
 v=\lambda\one_V+(i_1,i_2),\qquad \lambda=\bar\eps(v).
\]
Here $\lambda=\bar\eps(v)$ and $i_j=v_j-\lambda\one$ are uniquely determined by $v$, so this decomposition is unique.
Together with $I=\bigoplus_{d>0}U_d$, this gives
\[
 V=\VOAComplex\one_V\oplus(I\oplus I),\qquad
 V_0=\VOAComplex\one_V,\quad V_d=U_d\oplus U_d,\quad d>0.
\]
Thus $V$ has only nonnegative integral weights, each weight space is finite-dimensional, and $V_0=\VOAComplex\one_V$.
Therefore $V$ is a vertex operator algebra of CFT type.

Consider the projection onto the first coordinate,
\[
 \begin{aligned}
 p_1:V&\longrightarrow U,\\
 (u_1,u_2)&\longmapsto u_1.
 \end{aligned}
\]
It preserves the vacuum, the conformal vector, and the vertex operators, and is therefore a homomorphism of vertex operator algebras.
For every $u\in U$, we have $(u,\eps(u)\one)\in V$ and $p_1(u,\eps(u)\one)=u$, so $p_1$ is surjective.
On the other hand, $p_1(u_1,u_2)=0$ if and only if $u_1=0$.
In this case, $(0,u_2)\in V$ is equivalent to $\eps(u_2)=\eps(0)=0$, that is, $u_2\in I$.
Thus
\[
 \ker p_1=\{(0,i):i\in I\}=0\oplus I.
\]
Since $I\neq0$ and $\one_V\notin0\oplus I$, this is a nonzero proper ideal of $V$. Hence $V$ is nonsimple.

Finally, we verify that the coordinate interchange $g$ is an automorphism.
It preserves the condition $\eps(u_1)=\eps(u_2)$ defining $V$ and satisfies $g\one_V=\one_V$ and $g\omega_V=\omega_V$.
For $u=(u_1,u_2),v=(v_1,v_2)\in V$, a coordinatewise calculation gives
\[
 \begin{aligned}
 g\bigl(Y_V(u,z)v\bigr)
 &=g\bigl(Y_U(u_1,z)v_1,Y_U(u_2,z)v_2\bigr)\\
 &=\bigl(Y_U(u_2,z)v_2,Y_U(u_1,z)v_1\bigr)\\
 &=Y_V((u_2,u_1),z)(v_2,v_1)\\
 &=Y_V(gu,z)gv.
 \end{aligned}
\]
Together with $g^2=\id_V$, this shows that $g\in\Aut(V)$.
Moreover, $\omega\neq0$ implies $g(\omega,0)=(0,\omega)\neq(\omega,0)$, so $g$ has order exactly $2$.

\smallskip\noindent\emph{(2) The action on an arbitrary weak $g$-twisted module.}
Let $W$ be an arbitrary weak $g$-twisted module.
Since $\omega\in I$, we may take
\[
 a=(\omega,0)\in V,\qquad b=(0,\omega)\in V.
\]
The vectors $a,b$ lie in different coordinates, so the coordinatewise action gives $Y_V(a,z)b=Y_V(b,z)a=0$.
On the other hand, $\omega_1\omega=L_U(0)\omega=2\omega$ gives
\[
 ga=b,\qquad gb=a,\qquad a_1a=2a,\qquad b_1b=2b.
\]
Apply Lemma \ref{lem:zero-paper} to $(u,v)=(a,b)$ and $(u,v)=(b,a)$, respectively, and take $s=n=1$ to obtain
\[
 \begin{aligned}
 0&=Y_W((ga)_1b,z)=Y_W(b_1b,z)=2Y_W(b,z),\\
 0&=Y_W((gb)_1a,z)=Y_W(a_1a,z)=2Y_W(a,z).
 \end{aligned}
\]
Since $\omega_V=a+b$, this implies $Y_W(\omega_V,z)=0$.

To determine the action of the remaining vectors, set
\[
 K_W=\operatorname{Ann}_V(W)
    :=\{v\in V:Y_W(v,z)=0\}.
\]
By \cite[Proposition 3.4]{LY}, $K_W$ is an ideal of $V$; this result applies to weak twisted modules without additional grading conditions.
The preceding calculation gives $\omega_V\in K_W$.
By the ideal property and skew symmetry, mode products of elements of the ideal with arbitrary elements of $V$ remain in the ideal.
Thus, for $v\in V_d$ and $d>0$,
\[
 (\omega_V)_1v=L_V(0)v=dv\in K_W.
\]
Since $d\neq0$, we obtain $v\in K_W$, and hence
\[
 \bigoplus_{d>0}V_d=I\oplus I\subseteq K_W.
\]
That is, all positive-weight vectors of $V$ have zero vertex operators on $W$.

Now, for any $v\in V$, use the decomposition in (1) to write $v=\bar\eps(v)\one_V+v_+$, where $v_+\in \bigoplus_{d>0}V_d$.
By $Y_W(v_+,z)=0$ and the vacuum axiom,
\[
 Y_W(v,z)
 =\bar\eps(v)Y_W(\one_V,z)+Y_W(v_+,z)
 =\bar\eps(v)\id_W.
\]
This proves \eqref{eq:scalar-counter}.

\smallskip\noindent\emph{(3) Deduction of $g$-regularity.}
By (2), every mode of $V$ acts on $W$ as a scalar operator, so every linear subspace of $W$ is a $g$-twisted submodule.
Choose a vector space basis $\{w_\alpha\}_{\alpha\in\mathcal A}$ of $W$.
This gives a direct sum decomposition of $g$-twisted modules
\[
 W=\bigoplus_{\alpha\in\mathcal A}\VOAComplex w_\alpha.
\]
Each summand $\VOAComplex w_\alpha$ is one-dimensional and hence irreducible.
Moreover,
\[
 0=Y_W(\omega_V,z)=\sum_{n\in\Z}L_W(n)z^{-n-2}
\]
implies $L_W(0)=0$.
Thus each $\VOAComplex w_\alpha$ has only weight $0$, its weight space is one-dimensional, and its weights satisfy the lower truncation condition in Definition \ref{def:graded-twisted}.
Therefore every weak $g$-twisted module is a direct sum of irreducible ordinary $g$-twisted modules, that is, $V$ is $g$-regular.

\smallskip\noindent\emph{(4) Failure of $C_2$-cofiniteness for $V$.}
Consider the surjective homomorphism of vertex operator algebras $p_1:V\to U$ constructed in (1).
The identity $p_1(v_{-2}w)=p_1(v)_{-2}p_1(w)$ and surjectivity give
\[
 \begin{aligned}
 p_1(C_2(V))
 &=\Span_\VOAComplex\{p_1(v)_{-2}p_1(w):v,w\in V\}\\
 &=\Span_\VOAComplex\{u_{-2}u':u,u'\in U\}=C_2(U).
 \end{aligned}
\]
It therefore induces a well-defined surjective linear map
\[
 \begin{aligned}
 V/C_2(V)&\longrightarrow U/C_2(U),\\
 v+C_2(V)&\longmapsto p_1(v)+C_2(U).
 \end{aligned}
\]
By the standard calculation of the $C_2$-algebra of the universal Virasoro vertex operator algebra \cite[Section 4.3.5, Exercise 4.29]{AM},
\[
 U/C_2(U)\simeq\VOAComplex[t],\qquad t=[\omega].
\]
Since $\VOAComplex[t]$ is infinite-dimensional, the above surjection implies $\dim V/C_2(V)=\infty$.
Thus $V$ is not $C_2$-cofinite.
\end{proof}

\begin{remark}
The vertex operator algebra $V$ constructed above is nonsimple and hence, by Proposition \ref{prop:unitaryprops}~(3), cannot admit a unitary structure.
Its zero central charge and nonzero conformal vector also contradict the necessary condition for unitarity in Remark \ref{rem:c0}.
Thus Proposition \ref{thm:counter-paper} shows that the unitary hypothesis in Theorem \ref{thm:main-intro} cannot simply be omitted while retaining only CFT type.
\end{remark}

Theorem \ref{thm:main-intro} establishes the regularity criterion for unitary vertex operator algebras of CFT type and arbitrary finite-order automorphisms, whereas Proposition \ref{thm:counter-paper} shows that it can fail for a nonsimple vertex operator algebra of CFT type. Since $g$-regularity implies $g$-rationality and the converse implication under $C_2$-cofiniteness follows from \cite[Theorem 3.7]{Yamauchi}, the remaining question is whether $g$-regularity forces $C_2$-cofiniteness for every simple vertex operator algebra of CFT type and every finite-order automorphism $g$, without assuming unitarity.

\end{document}